\documentclass{amsart}
\usepackage{tikz}
\usepackage{amssymb,latexsym,amsmath,extarrows,mathabx}
\usepackage{graphicx,mathrsfs}

\usepackage{hyperref,url}

\usepackage{amsthm}
\usepackage{amsfonts}

\usepackage{stmaryrd}
\usepackage{outlines}

\usepackage{libertinus}
\usepackage[T1]{fontenc}

\usepackage{mathabx}

\usepackage{mathptmx}
\usepackage{float}

\usepackage{enumerate}
\usepackage[shortlabels]{enumitem}
\usepackage{enumitem}

\usepackage{physics}
\usepackage{esint} 
\usepackage{eucal} 

\usepackage{anyfontsize}

\numberwithin{equation}{section}

\newtheorem{theorem}{Theorem}[section]
\newtheorem{lemma}[theorem]{Lemma}

\newtheorem{proposition}[theorem]{Proposition}
\newtheorem{remark}[theorem]{Remark}

\newtheorem{corollary}[theorem]{Corollary}

\newcommand{\RR}{\mathbb{R}}

\newcommand{\OO}{\Omega}

\newcommand{\NN}{\mathbb{N}}

\newcommand{\ZZ}{\mathbb Z }
\renewcommand{\SS}{\mathbb{S}}

\newcommand{\lleq}{\lesssim }
\newcommand{\ggeq}{\gtrsim }

\newcommand{\KK}{\mathcal K}

\newcommand{\eps}{\epsilon}
\newcommand{\veps}{\varepsilon}

\DeclareMathOperator\supp{supp}

\DeclareMathOperator\Hess{Hess}

\DeclareMathOperator\dist{dist}

\usepackage{xcolor}
\usepackage[dvipsnames]{xcolor}

\author{Simone Masserini}

\address{Johns Hopkins University}

\email{smasser1@jh.edu}

\title[Spectral projection estimates for strictly convex domains]{Spectral projection estimates for strictly convex domains: the Friedlander model}

\begin{document}
\begin{abstract}
    We prove $L^2 \to L^p$ spectral projection estimates for the Friedlander model of strictly convex domains in any dimensions. These estimates are sharp for any $p>p_b=\frac{6n+4}{3n-4}$, and sharp up to $\eps$-loss for $2\leq p\leq p_b$.
\end{abstract}
\maketitle 
\section{Introduction}

Spectral projection estimates play a central role in understanding the behavior of eigenfunctions of elliptic operators and the associated dispersive and Strichartz estimates for evolution equations. A fundamental result in this area was obtained by Sogge in his seminal work on $L^p$ norms of eigenfunctions and spectral clusters on compact Riemannian manifolds without boundary \cite{Sogge88}. Specifically, given a compact Riemannian manifold $(M,g)$ without boundary, let $\chi_h$ be the projection of the $L^2$ operator on the subspace spanned by Dirichlet eigenfunctions $e_j$ of the Laplace-Beltrami operator $\Delta_g$ for which the eigenvalue $-\lambda_j^2$ is such that $\lambda_j\in [h^{-1}, h^{-1}+1]$. Then Sogge showed that \begin{equation}\label{boundaryless}
\norm{\chi_h f }_{L^p(M)} \lleq \begin{cases}
    h^{- \qty(n\qty(\frac 1 2  - \frac 1 p ) - \frac 1 2 )} \norm{f}_{L^{2}(M)}&\qif \frac{2(n+1)}{n-1}\leq p \leq \infty\\
    h^{-\qty(\frac{n-1}{2})\qty(\frac 1 2 - \frac 1 p )}\norm{f}_{L^{2}(M)} &\qif 2\leq p<  \frac{2(n+1)}{n-1}.
\end{cases}
\end{equation}

In particular, it is possible to construct eigenfunctions on the sphere for which the two estimates are sharp: for the first one, one can take a zonal eigenfunction concentrated in a ball of radius $h$ on the sphere, while the second one is saturated by eigenfunctions that are supported in a $h^{1/2}$-neighbourhood of a geodesic.

The same examples can be modified for manifolds with boundaries, so in particular it is not possible to hope for better estimates. Furthermore, Grieser showed in \cite{Grieser1992} that on the unit disc, it is possible to construct eigenfunctions (both for the Dirichlet and the Neumann problem) that are concentrated on the $h^{2/3}$-neighbourhood of the boundary. These are called Rayleigh whispering gallery modes (see \cite{Rayleigh1920} and \cite{Rayleigh45} for the historical references). Thus it is not possible to improve the following bounds: \begin{equation}\label{maineq2}
\norm{\chi_h f }_{L^p} \lleq \begin{cases}
    h^{- \qty(n\qty(\frac 1 2  - \frac 1 p ) - \frac 1 2 )} \norm{f}_{L^{2}}&\qif p_b< p \leq \infty\\
    h^{-\qty(\frac 2 3  + \frac{ n-2}{2})\qty(\frac 1 2 - \frac 1 p ) }\norm{f}_{L^{2}} &\qif 2\leq p\leq   p_b,
\end{cases} 
\end{equation}

where $p_b=\frac{6n +4}{3n-4}$.

In \cite{SS95}, H. Smith and C. D. Sogge showed that outside a strictly convex obstacle in Euclidean space, there are no whispering gallery modes-phenomena, and it is possible to obtain the estimates described in equation \ref{boundaryless}, as in the boundaryless case. Later, Smith and Sogge further extended spectral projection bounds to general compact 2-dimensional manifolds with boundary in \cite{SS07}, where they showed that \ref{maineq2} is true. 

In 2014, O. Ivanovici, G. Lebeau, and F. Planchon introduced in their paper \cite{ILP14} a new approach to study the wave equation inside strictly convex domains, by analyzing the Friedlander model. Their method captures the principal boundary reflection phenomena through an explicitly solvable model that has the essential structure of the full problem, and was later extended to any manifold with convex boundary by the same authors together with R. Lascar in \cite{ILLP23}. This framework has proven to be remarkably effective and has inspired subsequent works that refine and extend dispersive and Strichartz estimates for domains with boundary.

In this paper we prove sharp spectral projection estimates for strictly convex domains in the Friedlander model. Two key tools that will be used to establish the final estimates are the Airy–Poisson formula introduced by Ivanovici, Lebeau, and Planchon in \cite{ILP21}, and a new $L^4$ estimate for the kernel.

Specifically, let $\OO_n :=\{(x,y) \in \RR^n: x>0, \; y\in \RR^{n-1}\}$ be the half space, and let $\Delta_n$ be the Friedlander operator:\[
\Delta_n= \partial_x^2 + (1+x)\Delta_y.
\]

\begin{remark}
    We are going to assume Dirichlet boundary conditions, but the discussion can be easily generalized to Neumann boundary conditions.
\end{remark}

An equivalent way to formulate the problem, is to consider the smooth version of the spectral projection kernel, that with a slight abuse of notation will be denoted again as $\chi_h$. Specifically, this is defined as\[
\chi_h:=\int_{-\infty}^{\infty} \rho(t) e^{it\sqrt{-\Delta_n} - \frac i h t } dt
\]
where $\rho \in C^{\infty}_0(1/200, 1/100).$

The main result is the following:

\begin{theorem}\label{mainth}For every $n\geq 3$, the spectral projection kernel satisfies:\begin{equation}\label{maineq}
\norm{\chi_h f }_{L^p} \lleq h^{- \qty(n\qty(\frac 1 2  - \frac 1 p ) - \frac 1 2 ) } \norm{f}_{L^{2}}\qif p_b< p \leq \infty
    \end{equation}
    and for every $\eps>0$,
\begin{equation}
    \norm{\chi_h f }_{L^p}\lleq _\eps h^{-\qty(\frac 2 3  + \frac{ n-2}{2})\qty(\frac 1 2 - \frac 1 p )  - \eps}\norm{f}_{L^{2}} \qif 2\leq p\leq p_b,
\end{equation}
where $p_b=\frac{6n +4}{3n-4}$.
\end{theorem}

Given a smooth nonnegative function $\psi_1$ compactly supported near 1, let $K$ be the kernel of  $\psi_1(hD_y) \chi_h\chi^\star_h\psi_1(hD_y)$. As we are going to show in Section \ref{maintheoremproof}, the main theorem is implied by the following two results:
\begin{theorem}\label{2mainth}
    Given two points $(x, y)$ and $(x', y')$ in $\Omega_n$ with $x, x' \in \RR^+$ and $y, y'\in \RR^{n-1}$, if $|y-y'|\lleq h^{1/2}$, the kernel $K$ satisfies the following estimate:\begin{align}\label{kernelfinalestimate}
        |K & ((x,y), (x', y'))|\lleq \frac{1}{(h|y-y'|)^{\frac{n-1}{2}}}.
    \end{align}
\end{theorem}

\begin{proposition}\label{main_prop}
The kernel $K$ satisfies, uniformly in $a>0$,
\[
 \iint \left| (hr)^{\frac {n-2} 2 } K((a,0),(x,\bar r))\right|^4 dx dr
\lleq_\eps \frac{1}{h^{2+\eps}}.
\]
where $\bar r = (r, 0, ..., 0) \in \RR^{n-1}.$
\end{proposition}

After completing this paper, the author learned of two independent works carried out in parallel with the present one. O. Ivanovici and F. Planchon \cite{IP26} prove spectral projection estimates for the Friedlander model without $\eps$-loss for all exponents and also establish corresponding estimates on the unit ball. Guo, Miao, Song, Zhang and Zheng \cite{GMSZZ26} independently establish spectral projection estimates on the unit ball in dimensions $n\geq 3$. The proofs in both works rely on bilinear restriction estimates and differ significantly from the one presented here.

\textit{Notation}. Given two quantities $A$ and $B$ we are going to denote $A\lleq B$ if there is a constant $C$ such that $A\leq C\cdot B $. The constant itself may vary, but does not depend on the specific parameters considered (it may depend on the dimension). Moreover, we are going to say that $A\approx B$ if both $A\lleq B$ and $B\lleq A$.

\textbf{Acknowledgements.} The author would like to sincerely thank his advisor Chris Sogge for suggesting the problem and for his guidance and support throughout this work.

\section{Digression on Airy functions}\label{Airysection}

Given $z\in \mathbb C$, define the Airy function $Ai$ as the integral\begin{equation}\label{airyintegral}
    Ai(z) := \frac 1 {2\pi}\int_\RR e^{i \frac{t^3} 3 +itz} dt.
\end{equation}

Notice that if we restrict to $z\in \RR$, then the Airy function represents the solution of the Airy equation:\[
u''(z) - z u(z)=0. 
\]

In particular, all the zeros of the Airy function are real and strictly negative. We are going to denote with  $\{-\omega_k\}$ the zeros of the Airy function in decreasing order.

Again, for $z \in \mathbb C $, define \[
A_{\pm}(z):= e^{\mp i\frac \pi 3 } Ai\qty(e^{\mp i \frac \pi 3} z ).
\]

Then $Ai(-z) = A_+(z) + A_-(z)$. The following lemmas were proved in \cite{ILP20}.

\begin{lemma}
    For every $\omega \in \RR $ define the function \begin{equation}\label{definitionofL}
        L(\omega):= \pi + i \log \frac{A_-(z)}{A_+(z)}.
    \end{equation} Then $L$ is an analytic function, real values and strictly increasing, with $L(0)=\frac \pi 3 $ and \begin{equation}\label{definitionofB}
        L(\omega)=\frac 4 3 \omega ^{3/2} + \frac \pi 2 - B(\omega^{3/2})
    \end{equation}
    where $B(u) \sim \sum_{k=1}^\infty b_k u^{-k}$ with $b_k\in \RR$ and $b_1>0$.
\end{lemma}

\begin{lemma}[Airy-Poisson formula]\label{AiryPoisson}
    In the sense of distribution\begin{equation}\label{AiryPoissonEq}
        \sum_{k=1}^\infty \frac 1 {L'(\omega_k)} \delta_0(\omega - \omega_k) = \frac 1 {2\pi}\sum_{N \in \ZZ} e^{-i N L(\omega)},
    \end{equation}
    where $\delta_0$ is the Dirac delta function.
\end{lemma}

\subsection{Whispering gallery modes}

From the definition of the Laplacian for the Friedlander model $\Delta_n:=\partial^2_x + (1+x)\Delta_y$, notice that by taking the Fourier transform on the $y$ variable, we obtain \[
-\Delta_{n, \eta} =-\partial_x^2 + (1+x)\eta^2.
\]

Thus we can characterize the eigenfunctions of the Friedlander Laplacian using the Airy equation. If $\eta\neq 0$, then $-\Delta_{n,\eta}$ is self-adjoint and positive on $L^2(\RR^+) $. Moreover, there exists a base of eigenfunctions $\{e_k\}$ of $-\Delta_{n, \eta}$ relative to the eigenvalues $\lambda_k(\eta)$. Explicitly, for every $k$, the eigenfunction $e_k$ satisfies the equation:\[
-\partial^2_x e_k(x,\eta) + (1+x)\eta^2e_k(x,\eta) = \lambda_k(\eta) e_k(x, \eta),
\]
with initial condition $e_k(0,\eta)=0$. In particular, the eigenfunctions\begin{equation}
e_k(z,\eta)= \sqrt{2\pi}\frac{|\eta|^{1/3}}{\sqrt{L'(\omega_k)}} Ai(|\eta|^{2/3} z-\omega_k)
\end{equation}
form an orthonormal basis for $L^2(\RR_{>0})$ (here $L$ was defined in \ref{definitionofL}). One can verify that $\norm{e_k(\ \cdot \: , \eta)}_{L^2(\RR_{\geq 0 })}=1$. The corresponding eigenvalues are given by $\lambda_k(\eta) = |\eta|^2 + \omega_k |\eta|^{\frac 4 3 }.$

Moreover, it is possible to write the (one dimensional) $\delta$ function as\[
\delta_a(x)=\sum_{k= 1 }^{\infty } e_k(x,\eta ) e_k(a,\eta).
\]

All the previous statements are carefully proven in \cite{ILP20} and \cite{ILP21}.

\subsection{Solutions to the wave equation}

For the following part of the discussion, we are always going to take $\psi_j$ with $j\geq 1$ to be a smooth nonnegative cutoff functions. Moreover, $\Psi_j$ for $j\geq 1 $, will generally denote the product of the cutoffs. 

We can write the localized version of the Green function for the wave equation in $n$ dimensions as \begin{equation}\label{GreenFunc}
    G_h^{\pm}((a,b,s) , (x,y,t))=\sum_{k=1}^\infty \int_{\RR^{n-1}} e^{\pm i(s-t)\sqrt{\lambda_k(\theta) } + i(y-b)\cdot \theta } e_k(\theta, a)  e_k(\theta, x) d\theta.
\end{equation}
with $a, x \in \RR^+, y,b\in \RR^{n-1}, t,s\in \RR.$

As observed in remark 1.10 of \cite{ILP14}, we may localize the integral by adding a spectral cutoff $\psi_2(h\sqrt{\lambda_k(\theta)})$ under the integration with respect to $\theta $, where $\psi_2$ is a smooth function compactly supported in $(19/20, 21/20)$. That corresponds to adding the localization $\psi_2(hD_t)$, and this does not change the final value of the integral up to an error of $O(h^\infty).$

Without loss of generality, if we allow $t$ to be not necessarily positive, we can set $s=0$ and we are write the kernel $\chi_h^\star \chi$ as: \[
\chi_h^\star \chi((a,b), (x,y)) =\sum_\pm
\int (\rho* \rho(-\cdot)) (t) e^{-i \frac t h} G_{h}^{\pm}((a,b,0) , (x,y,t)) dt
\]

where $\rho$ is a nonnegative, smooth function supported on $\qty [\frac 1 {200},  \frac 1 {100}].$ Let $\tilde \rho:=\rho* \rho(-\cdot)$, then $\tilde \rho$ is a nonnegative smooth function supported inside the interval $[-\frac 1 {50}, \frac 1 {50}]$.

Again, exploiting the symmetry of the expression, we can assume that $y\geq 0$, $a\geq x$, and $b=0$, and we can focus on the positive part $G^+_{h}$.

Then it is convenient to make the change of variables $\theta=\eta/h$ and rewrite the integral as \begin{align}\label{stdker}
   \chi_h^\star \chi((a,0), (x,y)) =\sum_{k=1}^{\infty}
{\frac{1}{h^{n-1}} }\int_{\RR^{n-1}} &e^{i/h 
  \qty(y\cdot\eta+t|\eta|\sqrt{1+\omega_{k}(h/|\eta|)^{2/3}})-i t/h }e_k(a,\eta/h)e_k(x, \eta/h)\\
  &\times\tilde \rho(t)\psi_2\qty(|\eta|\sqrt{1+\omega_{k}
(h/\eta)^{2/3}})d\eta dt. \notag
\end{align}

On the other hand, by using Lemma \ref{AiryPoisson} we can recover an equivalent expression for the kernel. Specifically, by using the explicit expression for the eigenfunctions, we can rewrite \ref{stdker} as \begin{align}
    \chi_h^\star \chi((a,0), (x&,y))=\notag\\
    \frac 1 {h^{n-1}}\int \sum_{k=1}^{\infty}&e^{\frac i h (y\cdot \eta+t|\eta|\sqrt{1+\omega_{k}(h/|\eta|)^{2/3}})-i \frac t h } \frac{|\eta|^{2/3}}{h^{2/3}L'(\omega_k)} \psi_2\qty(|\eta|\sqrt{1+\omega_{k}
\qty(h /|\eta|)^{2/3}})\notag \\
    &\times \tilde \rho(t) Ai\qty(\qty(|\eta|/h)^{2/3} x-\omega_k)Ai\qty(\qty(|\eta|/h)^{2/3} a-\omega_k)d\eta dt. \notag
\end{align}

 From this expression, we can use the Airy-Poisson formula described in Lemma \ref{AiryPoisson} to represent the kernel equivalently as \begin{align}
    \chi_h^\star \chi&((a,0), (x,y))=\\
    & \frac 1 {(2\pi h)^{n-1} }\int \sum_{N\in \ZZ}\int e^{-iNL(\omega)}e^{\frac i h (y\cdot \eta+t|\eta|\sqrt{1+\omega (h/|\eta|)^{2/3}})-i \frac t h } Ai((|\eta|/h)^{2/3} x-\omega)\notag \\
    &\times Ai((|\eta|/h)^{2/3} a-\omega)\frac{|\eta|^{2/3}}{h^{2/3}} \tilde \rho(t) \psi_2\qty(|\eta|\sqrt{1+\omega
(h/|\eta|)^{2/3}})d \omega  d\eta dt. \notag
\end{align}

Then, by using the explicit integral representation of the Airy function \ref{airyintegral}, after taking $\alpha=\frac {h^{2/3}}{|\eta|^{2/3}} \omega,$ the kernel takes the following form
\begin{align}\label{poissker}
    \chi_h^\star \chi_h &(a,0),(x,y))=\\
    &=\frac 1 {(2\pi h)^{n+1}}\sum_{N\in \ZZ} \int e^{i\frac 1 h \left(\Phi_{N,a, x, y, h} (\alpha,t, \eta, \sigma , s)  \right) } \Psi_1 (t, \eta, \alpha, s, \sigma) ds d\sigma dt d\alpha d\eta.\notag
\end{align}

where \begin{align*}
    \Phi&_{N, a, x, y, h}(\eta, t ,\alpha,  \sigma , s)= \eta\cdot y  - t+\\& + |\eta|\qty(\sigma^3/3 +\sigma (x-\alpha) + s^3/3 +s(a-\alpha) -N h/|\eta| L((|\eta|/h)^{2/3}\alpha) + t\sqrt{1+\alpha}),
\end{align*}
and \begin{align}\label{oneofthecutoffs}
    \Psi_1(t, \eta, \alpha)=\tilde \rho (t) \cdot \psi_2(|\eta|\sqrt{\alpha+1}) \cdot |\eta|^{2}.
\end{align}
\begin{remark}
    We can further localize the Green function by adding a cutoff $\psi_1(h \omega)=\psi_1(\eta),$  with $\psi_1 \in C^\infty_c(0, \infty)$, that corresponds to a cutoff $\psi_1(h D_y)$ in the tangential direction $y$. Indeed the remaining part of the Green function corresponds to at most one reflection, so it can be dealt with as in \cite{SS07} or \cite{BSS} (see also \cite{ILP14}, remark 1.11). 
\end{remark}
The following proposition presents a self contained proof of this remark.
\begin{proposition}\label{transverse1reflection}
    Given a nonnegative function $\psi_1 \in C^\infty_c(0, \infty)$ that is equal to $1$ in the interval $(9/10, 11/10)$ and supported in $(4/5, 6/5)$, then we can deduce that \[
    |(1-\psi_1(hD_y))\chi_h^\star \chi_h (1-\psi_1(hD_y)) ((a,0),( x, y))| \lleq \frac{1}{h^{\frac{n-1}{2}}\dist ((a,0),( x,y))^{\frac{n-1}2}}.
    \]
\end{proposition}

\begin{corollary}\label{corollarydecay}
    The operator $\chi_h(1-\psi(hD_y))$ satisfies:\[
    \norm{\chi_h(1-\psi_1(hD_y)f}_{L^{p_c}_\infty}\lleq h^{-1/p_c} \norm{f}_{L^2}
    \] where $p_c=\frac{2(n+1)}{n-1}$. Therefore, for every $2\leq p\neq p_c$: \[
    \norm{\chi_h(1-\psi_1(hD_y)f}_{L^p}\lleq h^{-\alpha(p)} \norm{f}_{L^2}
    \]
    where $\alpha(p)=\frac{n-1} 2 \qty(\frac 1 2 -\frac 1 p )$ if $2\leq p<p_c$ and $\alpha(p)=n\qty(\frac 1 2 - \frac 1 p ) - \frac 1 2 $ if $p>p_c$.
\end{corollary}
\begin{proof}[Proof of Corollary \ref{corollarydecay}]
    The proof follows from the the adaptation of Bourgain's argument presented in \cite{Sogge15}, since we have the decay of the kernel obtained in Proposition \ref{transverse1reflection}. 
\end{proof}

\begin{proof}[Proof of Proposition \ref{transverse1reflection}] The proposition follows from a stationary phase argument using the kernel representation \ref{poissker}. First, notice that we can assume that $a,x \leq 1/20$. This is because the integrand is supported in $|t|<1/50$, thus for $a>1/20$ (the case where $x>1/20$ is symmetric), the singular support of the operator $e^{\pm it{\sqrt{-\Delta_n}}}\delta_{(x,y)=(a,0)}$ has not yet reached the boundary $x=0$ due to finite speed propagation, thus we can reduce to the boundaryless case, and we can deduce the conclusion from e.g. Lemma 5.1.3 in \cite{Sogge_2017_book_cambridge}.

Moreover, since $\alpha>0$, the localization $\psi_2(|\eta| \sqrt{1+\alpha})$ implies that $|\eta| \leq 21/20$, thus, adding the cutoff $1-\psi_1(hD_y)$ means that we are only considering the region where $|\eta| \in (0, 9/10)$. Therefore, under these conditions, in the support of $\psi_2(|\eta| \sqrt{1+\alpha})$, we have that $\alpha\geq 1/10$. In particular, for $a,x\leq 1/20$ we can deduce that $\alpha-a \approx \alpha$ and $\alpha-x\approx\alpha.$ Moreover, we have that $\alpha^{1/2} |\eta| \approx 1$ even when $\eta\to 0$. Then, applying stationary phase with respect to $s$ and $\sigma$, we slight abuse of notation, we can reduce to analyze the phase \begin{align*}
    \Phi_N = &\eta\cdot y - t+NhB(|\eta|\alpha^{3/2}/h)\\
    &+|\eta|\qty(-\veps_a\frac 2 3 (\alpha-a)^{3/2} - \veps_x \frac 2 3 (\alpha-x)^{3/2} -\frac 4 3 N \alpha^{3/2} + t\sqrt{\alpha+1}) 
\end{align*}
with $(\veps_a, \veps_x)= (\pm 1, \pm 1).$

Hence, differentiating with respect to $\alpha$ and using the properties of the $B$ function defined in \ref{definitionofB}, 
\[
\partial_\alpha \Phi_N =  |\eta|\qty(-\veps_a(\alpha-a)^{1/2} - \veps_x  (\alpha-x)^{1/2} -2 N \alpha^{1/2} + \frac t{2\sqrt{\alpha+1}}) +O(|N|\alpha^{-2}h^2).
\]

In particular, if $\veps_a + \veps_x + 2N\neq 0$ then the derivative with respect to $\alpha$ is bounded from below by $|\eta|\sqrt{\alpha} (1+|N|)\approx 1+|N|,$ and we can integrate by parts obtaining a summable $O(h^\infty)$ contribution. 

Therefore, assuming that $\veps_a + \veps_x + 2N=0$, the possible values for $N$ are in the set $\{-1, 0, 1\}$. We can absorb the contribution given by the function $B$ in the amplitude (see also remark \ref{noBanymore}), and the phase simplifies to \[
\Phi_N = \eta\cdot y + |\eta|\qty(-\veps_a\frac 2 3 (\alpha-a)^{3/2} - \veps_x \frac 2 3 (\alpha-x)^{3/2} -\frac 4 3 N \alpha^{3/2} + t\sqrt{\alpha+1}) - t
\]

Then, the full representation of the kernel becomes:\begin{align}
    (1-\psi_1(hD_y))\chi_h^\star \chi(1-\psi_1(h&D_y))((a,0)(x,y))= \label{newintegral}\\
    =O(h^\infty)+\frac{1}{h^{n+1}}\int\sum_{N, \veps_a, \veps_x} &e^{i\Phi_N/h}\tilde \rho (t)(1-\psi_1(\eta))\psi_2(\eta\sqrt{\alpha+1}) \notag \\
    &\times |\eta|^2 \frac{h\cdot p_{\veps_a, \veps_x, N}}{|\eta|((\alpha-a)(\alpha-x))^{1/4}}d\eta dt d \alpha\notag
\end{align}
for some symbols $p_{\veps_a, \veps_x, N}$ of order 0.

For fixed $\eta\neq0$, set $\widetilde{\alpha}:=|\eta|^2\alpha$, and $\widetilde \Phi_N (\widetilde \alpha, \eta, t)= \Phi_N(\widetilde \alpha/|\eta|^2, \eta, t)$:
\[
\widetilde{\Phi}_N(t,\widetilde{\alpha},\eta)= \eta\cdot y-\frac{2\qty[\eps_a(\widetilde{\alpha}-a|\eta|^2)^{3/2}+\eps_x(\widetilde{\alpha}-x|\eta|^2)^{3/2}+2N\widetilde{\alpha}^{3/2}]}{3|\eta|^2}+t\sqrt{\widetilde{\alpha}+|\eta|^2}-t.
\]
In particular, in the support of the cutoffs, since $|\eta|\leq 9/10$, we have that 
\[
\frac{37}{400}\leq\widetilde{\alpha}\leq\frac{441}{400}, \qquad \widetilde{\alpha}-a|\eta|^2\geq\frac{13}{250}.
\]
Since $\eps_a+\eps_x+2N=0$, rationalizing the square roots implies
\begin{align*}
\partial_t\widetilde\Phi_N &= \sqrt{\widetilde{\alpha}+|\eta|^2}-1,\\
\partial_{\widetilde{\alpha}}\widetilde\Phi_N&=\frac{t}{2\sqrt{\widetilde{\alpha}+|\eta|^2}}+\frac{\eps_a a}{\sqrt{\widetilde{\alpha}-a|\eta|^2}+\sqrt{\widetilde{\alpha}}}+\frac{\eps_x x}{\sqrt{\widetilde{\alpha}-x|\eta|^2}+\sqrt{\widetilde{\alpha}}}.
\end{align*}
These expressions extend smoothly to $\eta=0$, with uniform bounds for all their derivatives in $(t,\widetilde{\alpha})$.

The first equation shows that the only critical point in $\widetilde\alpha$ is $\widetilde{\alpha}_c=1-|\eta|^2,$ and the second then determines a unique $t_c$. Moreover,
\[
\Hess_{(t,\widetilde{\alpha})}\widetilde \Phi_N=
\begin{pmatrix}
0&\frac{1}{2\sqrt{\widetilde{\alpha}+|\eta|^2}}\\
\frac{1}{2\sqrt{\widetilde{\alpha}+|\eta|^2}}&\partial_{\widetilde{\alpha}}^2\widetilde \Phi_N
\end{pmatrix}.
\]
In particular, $\det\Hess_{(t,\widetilde{\alpha})}\widetilde \Phi_N\mid_{(t_c,\widetilde\alpha_c)}=-\frac 1 4$.

Moreover, in the fixed compact set,
\[
|\nabla_{t,\widetilde{\alpha}}\widetilde \Phi_N|\ggeq|t-t_c|+|\widetilde{\alpha}-\alpha_c|.
\]
Thus we can conclude a uniform nonstationary phase estimate away from the critical set. Indeed, inside the compact set, we have that, after computing the jacobian of the transformation $d\alpha=|\eta|^{-2} d \widetilde{\alpha}$, the amplitude and its derivatives in $\widetilde{\alpha}$ are uniformly bounded.

Writing the transformed amplitude, including the cutoffs, as
$\widetilde b_N$, the two-dimensional stationary-phase theorem
therefore implies that for every fixed $\eta$, 
\[
\left|\int e^{i\widetilde \Phi_N(t,\widetilde{\alpha},\eta)/h}\widetilde b_N(t,\widetilde{\alpha},\eta)dtd\widetilde{\alpha}\right|\leq Ch,
\]
where $C$ is independent of $\eta$ and $h$.

Then we can conclude by integrating the absolute value in $\eta$ in the relevant set, since
\[
h^{-n}\int_{|\eta|\leq 9/10}Ch d\eta \lleq \frac 1 {h^{n-1}}.
\]
In particular, for $|a-x|+|y|\lleq h$, $h^{1-n}\lleq(h(|a-x|+|y|))^{-(n-1)/2}$, and this takes care of the potentially problematic set where $\eta \to 0$ and $\alpha \to \infty$.

If $|a-x|+|y|\geq h$, insert a smooth cutoff that separates $\alpha\ggeq (|a-x|+|y|)/h$ and $\alpha \lleq (|a-x|+|y|)/h$. In particular, this smooth cutoff will have once again bounded derivatives with respect to $\widetilde \alpha$. 

Then, in the first case, we have necessarily that in the supports of the amplitude, $|\eta|\lleq (h/(|a-x|+|y|))^{1/2}$, thus, using a similar argument as before, we can apply stationary phase in the two variables $\widetilde{\alpha}$ and $t$, obtaining the same gain $O(h)$, and then integrating the absolute value in $\eta,$ we reach the concludion because 
\[
h^{-n}\int_{|\eta|\lleq (h/(|a-x|+|y|))^{1/2} }Ch d\eta \lleq\frac 1 {(h(|a-x|+|y|))^{(n-1)/2}}
\]

Now consider the bounded set $\widetilde \alpha \lleq |\eta|^2(|a-x|+|y|)/(h)$, thus we can directly apply stationary phase in $\widetilde \alpha, t, \eta$. Observe that the phase is critical with respect to $t$ if and only if $|\eta|={\sqrt{1-\widetilde\alpha}}$. Moreover, the critical set $(t_c, \eta_c, \widetilde\alpha_c)$ has to satisfy
\begin{align*}
0&=\nabla_\eta\widetilde{\Phi}_N
= y+\frac{t\eta}{\sqrt{\widetilde{\alpha}+|\eta|^2}}\\
&+\frac{2\eta}{3|\eta|^4}\qty[\eps_a(2\widetilde{\alpha}+a|\eta|^2)\sqrt{\widetilde{\alpha}-a|\eta|^2}+\eps_x(2\widetilde{\alpha}+x|\eta|^2)\sqrt{\widetilde{\alpha}-x|\eta|^2}+4N\widetilde{\alpha}^{3/2}].
\end{align*}

and 
\[
0=\partial_{\widetilde{\alpha}}\widetilde \Phi_N=\frac{t_c}{2\sqrt{|\eta_c|^2+\widetilde{\alpha}_c}}-\frac{\veps_x\sqrt{\widetilde{\alpha}_c-x|\eta_c|^2}+\veps_a\sqrt{\widetilde{\alpha}_c-a|\eta_c|^2}+2N\sqrt{\widetilde{\alpha}_c}}{|\eta_c|^2}.
\]

This last equation implies that, after rationalizing the differences, for $N=0$ we have that $|t_c|\lleq |a-x|$ and  for $N=\pm 1$, $|t_c|\lleq |a+x|$. In particular, we can assume that $|t|\lleq |a-x|$ for $N=0$ (resp. $|t|\lleq |a+x|$ for $N=\pm1$) and integrate by parts in $\alpha$ in the complementary region. 

Moreover, we can add these two equations in order to cancel the contribution given by $t_c$: 
\begin{align}
    \label{crit_no_t}\Big(&\nabla_\eta -2\eta_c\partial_{{\widetilde{\alpha}}}\Big)\Phi_N=\\
    &=y  + \frac 4 3 \frac{\eta_c}{|\eta_c|^4}N\sqrt{{\widetilde{\alpha}}_c}(2{\widetilde{\alpha}}_c+3|\eta_c|^2)
    + \frac 2 3 \frac{\eta_c}{|\eta_c|^4}\qty(\veps_a(\widetilde{\alpha}_c-a|\eta_c|^2)^{1/2}+\veps_x(\widetilde{\alpha}_c-x|\eta_c|^2)^{1/2})\notag \\
    &\times \qty(\widetilde{\alpha}_c+(3+a+x)|\eta_c|^2+\veps_x\veps_a((\widetilde{\alpha}-a|\eta_c|^2)(\widetilde{\alpha}_c-x|\eta_c|^2))^{1/2})\notag
\end{align}

Thus we can write the hessian with respect to $\eta, t$ and $\widetilde{\alpha}$ of the phase in the critical points as \begin{equation}
    \Hess \Phi_N(\eta_c, t_c, \widetilde\alpha_c)=\begin{pmatrix}
    -\frac{y\cdot \eta_c}{|\eta_c|^2}\qty(I-\frac{\eta_c \otimes \eta_c}{|\eta_c|^2} ) + \frac{4\widetilde{\alpha}_c^2\eta_c\otimes\eta_c }{|\eta_c|^4}\partial_{\widetilde{\alpha}}^2 \widetilde\Phi_N & \eta_c & -\frac{2\widetilde{\alpha}_c\eta_c}{|\eta_c|^2}\partial_{\widetilde{\alpha}}^2 \widetilde\Phi_N \\
    \eta_c^T & 0 & \frac 1 2\\
    -\frac{2\widetilde{\alpha}_c\eta_c^T}{|\eta_c|^2}\partial_{\widetilde{\alpha}}^2 \widetilde\Phi_N &\frac 1 2 & \partial_{\widetilde{\alpha}}^2 \widetilde\Phi_N
\end{pmatrix}
\end{equation}
where \[
\partial_{\widetilde{\alpha}}^2 \widetilde\Phi_N= -\frac{t}{4} - \frac{1}{2|\eta_c|^2}\qty(\frac{\veps_a}{(\widetilde{\alpha}_c-a|\eta_c|^2)^{1/2}}+\frac{\veps_x}{(\widetilde{\alpha}_c-x|\eta_c|^2)^{1/2}} +2N\widetilde{\alpha}_c^{-1/2})
\] and this is well defined, since $\alpha\geq 1/10$ and $a, x\leq 1/20$, and $\eta>0$

So the determinant of the hessian in the critical points is \begin{align*}
\det\Hess &\widetilde\Phi_N(\eta_c, t_c, \widetilde\alpha_c)= \frac{1}{|\eta_c|^2}\qty(-\frac{\eta_c\cdot y}{|\eta_c|^2})^{n-2}\Bigg(2N (1+\widetilde{\alpha_c})\widetilde{\alpha_c}^{-1/2}+\\
&+\frac{\veps_a}{(\widetilde{\alpha}_c-a|\eta_c|^2)^{1/2}}+\frac{\veps_x}{(\widetilde{\alpha}_c-x|\eta_c|^2)^{1/2}}+\veps_a(\widetilde{\alpha}_c-a|\eta_c|^2)^{1/2}+\veps_x(\widetilde{\alpha}_c-x|\eta_c|^2)^{1/2} \Bigg)
\end{align*}

Then if $N=0$, we can assume that $\veps_a=-\veps_x$, and we can simplify equation \ref{crit_no_t} as 
\begin{align*}
    \Big(\nabla_\eta &- 2\eta_c\partial_{\widetilde{\alpha}}\Big)\Phi_0=y  + \veps_a\frac 2 3 \frac{\eta_c}{|\eta_c|^4}\Big((\widetilde{\alpha}_c-a|\eta_c|^2)^{1/2}-(\widetilde{\alpha}_c-x|\eta_c|^2)^{1/2}\Big)\\
    &\times \Big(\widetilde{\alpha}_c+(3+a+x)|\eta_c|^2-((\widetilde{\alpha}-a|\eta_c|^2)(\widetilde{\alpha}_c-x|\eta_c|^2))^{1/2}\Big)
\end{align*}

In particular, we have that $\frac{\widetilde{\alpha}_c+(3+a+x)|\eta_c|^2-((\widetilde{\alpha}-a|\eta_c|^2)(\widetilde{\alpha}_c-x|\eta_c|^2))^{1/2} }{|\eta_c|^2}\in (3, 6)$, and this implies that $|y|\approx |a-x||\eta_c|$.

The determinant of the hessian is
\begin{align*}
    &\det\Hess \widetilde\Phi_0=\\
    &\frac{\veps_a(a-x)}{2|\eta_c|^2}\qty(-\frac{\eta_c\cdot y}{|\eta_c|^2})^{n-2}
\frac{1-\sqrt{(\widetilde{\alpha}_c-a|\eta_c|^2)(\widetilde{\alpha}_c-x|\eta_c|^2)}}{\sqrt{(\widetilde{\alpha}_c-a|\eta_c|^2)(\widetilde{\alpha}_c-x|\eta_c|^2)}\qty(\sqrt{\widetilde{\alpha}_c-a|\eta_c|^2}+ \sqrt{\widetilde{\alpha}_c-x|\eta_c|^2})}
\end{align*}

For $N=\pm1$ we have that $\veps_a=\veps_x=\mp 1$, and we can once again exploit \ref{crit_no_t}, to deduce that

\begin{align*}
    \Big(\nabla_\eta &- 2\eta_c\partial_{\widetilde{\alpha}}\Big)\Phi_{\pm 1}=\\
    =&y  \pm \frac 4 3 \frac{\eta_c}{|\eta_c|^4}\sqrt{\widetilde{\alpha}_c}(2\widetilde{\alpha}_c+3|\eta_c|^2) \mp\frac 2 3 \frac{\eta_c}{|\eta_c|^4}\qty((\widetilde{\alpha}_c-a|\eta_c|^2)^{1/2}+(\widetilde{\alpha}_c-x|\eta_c|^2)^{1/2})\\
    &\times \qty(\widetilde{\alpha}_c+(3+a+x)|\eta_c|^2+((\widetilde{\alpha}-a|\eta_c|^2)(\widetilde{\alpha}_c-x|\eta_c|^2))^{1/2})
\end{align*}

thus, similarly with what done before, $|y| \approx (a+x)|\eta_c|.$ Moreover, the determinant of the hessian becomes:

\begin{align*}
    \det\Hess \widetilde\Phi_{\pm 1}=\mp\frac{1}{2|\eta_c|^2}
\left(-\frac{\eta_c\cdot y}{|\eta_c|^2}\right)^{n-2} &\left(\frac{x\left(1-\sqrt{\widetilde{\alpha}_c(\widetilde{\alpha}_c-x|\eta_c|^2)}\right)}{\sqrt{\widetilde{\alpha}_c}\sqrt{\widetilde{\alpha}_c-x|\eta_c|^2}\left(\sqrt{\widetilde{\alpha}_c}+\sqrt{\widetilde{\alpha}_c-x|\eta_c|^2}\right)} \right.\\ &+ \left.\frac{a\left(1-\sqrt{\widetilde{\alpha}_c(\widetilde{\alpha}_c-a|\eta_c|^2)}\right)}{\sqrt{\widetilde{\alpha}_c}\sqrt{\widetilde{\alpha}_c-a|\eta_c|^2}\left(\sqrt{\widetilde{\alpha}_c}+\sqrt{\widetilde{\alpha}_c-a|\eta_c|^2}\right)} \right).
\end{align*}

because \[
\frac{\widetilde{\alpha}_c+1-x|\eta_c|^2}{\sqrt{\widetilde{\alpha}_c-x|\eta_c|^2}}-\frac{\widetilde{\alpha}_c+1}{\sqrt{\widetilde{\alpha}_c}}=\frac{x|\eta_c|^2\left(1-\sqrt{\widetilde{\alpha}_c(\widetilde{\alpha}_c-x|\eta_c|^2)}\right)}{\sqrt{\widetilde{\alpha}_c}\sqrt{\widetilde{\alpha}_c-x|\eta_c|^2}\left(\sqrt{\widetilde{\alpha}_c}+\sqrt{\widetilde{\alpha}_c-x|\eta_c|^2}\right)} 
\]
and similarly for $a$. 

But $1-\sqrt{(\widetilde{\alpha}_c-a|\eta_c|^2)(\widetilde{\alpha}_c-x|\eta_c|^2)}\approx |\eta_c|^2$ because $\widetilde\alpha_c=1-|\eta_c|^2,$ and similarly $1-\sqrt{\widetilde{\alpha}_c(\widetilde{\alpha}_c-x|\eta_c|^2)} \approx |\eta_c|^2$. Thus, we can conclude that \[
|\det\Hess \Phi_0(\eta_c, t_c, \widetilde{\alpha_c}) |\approx \frac{|y|^{n-2} |a-x|}{|\eta_c|^{n-2}}\approx  |a-x|^{n-1}
\]
and 
\[
|\det\Hess \Phi_{\pm 1}(\eta_c, t_c, \widetilde{\alpha_c})| \approx \frac{|y|^{n-2} |a+x|}{|\eta_c|^{n-2}}\approx  |a+x|^{n-1} 
\]

Then we can prove that this is a uniform gain by making another change of variables: for $N=0$ take $\widetilde{t}:= t/|a-x|$. With this change of variables, $\widetilde{t}_c$ is bounded and $\qty|\det\Hess_{\eta,\widetilde{t}, \widetilde\alpha} \qty(\frac{\Phi_0(\eta_c, |a-x|\widetilde{t}_c, \widetilde\alpha_c)}{|a-x|})|\approx 1$, thus we can apply stationary phase with large parameter $\lambda=|a-x|/h\ggeq 1 $ and, after taking into account of the Jacobian $dt=|a-x| d \widetilde{t}$ and the prefactor $h^{-n}$, we obtain that the integral relative to $N=0$ is bounded by $\frac 1{h^n} \frac{|a-x|}{\lambda^{(n+1)/2}}= \frac{1}{(h|a-x|)^{(n-1)/2}}.$ And since in the critical set we necessarily have that $y\approx |\eta_c||a-x|\lleq |a-x|, $ then we can deduce that the same integral is bounded by $\frac{1}{(h(|a-x| + |y|))^{(n-1)/2}}$.

The same argument can be applied to $N=\pm1$ by taking $\widetilde{t}= t/|a+x|$, and we finally conclude that 
\begin{align*}
    (1-&\psi_1(hD_y))\chi^\star_h \chi_h(1-\psi_1(hD_y))((a,0)(x,y))\lleq \frac{1}{h^{(n-1)/2}(|a-x|+|y|)^{(n-1)/2}} + O(h^\infty).
\end{align*}
 
\end{proof}

From now on, let $K((a,0)(x,y))$ be the kernel of $\psi_1(hD_y)\chi^\star_h\chi_h\psi_1(hD_y)$.

Then, notice that in the shared support of $\psi_2\qty(|\eta|\sqrt{1+\omega_k(h/|\eta|)^{2/3}})$ and $\psi_1(|\eta|)$ we have that $k\leq C/h$ for some constant $C$. Indeed, those two conditions translate to $4/5\leq |\eta|\leq 6/5$ and $19/20\leq |\eta|\sqrt{1+\omega_k(h/|\eta|)^{2/3}}\leq 21/20$. Thus, after rearranging, this implies that $\omega_k(h/|\eta|)^{2/3}\leq (21/16)^2-1$, thus $\omega_k h^{2/3}\leq C_1$, for some constant $C_1$ and, by using the fact that $\omega_k\approx k^{2/3}$, we conclude that there exists a constant $C$ such that\[\psi_2\qty(|\eta|\sqrt{1+\omega_k(h/|\eta|)^{2/3}})\psi_1(|\eta|)=0\qquad \text{for every $k\geq C/h$, and for every $\eta$.}
\] 
Thus we can just consider to the summation for $1\leq k \leq C/h.$ 
This also implies the $L^\infty$ bound $|K((a,0), (x,y))|\lleq h^{-n+1}$ (see Lemma \ref{sumboundsmall}).

To isolate the integration in $t$, it is useful to make once again a change of variables in the following way:
\[
 u=\frac{\eta\sqrt{1+\omega_k(h/\eta)^{2/3}}-1}{h},
 \qquad
 d\eta=h \frac{\sqrt{1+z_k(u)}}{1+\frac23 z_k(u)} du,
\]
where $z_k(u)$ is defined implicitely as
\[
 z_k(u):=z_k(\eta_c(k,u))
=\eta_c(k,u)^{-2/3}h^{2/3}\omega_k<1,
 \qquad
 \eta_c(k,u):=\frac{1+hu}{\sqrt{1+z_k(u)}}.
\]

Here $-\omega_k$ is the $k$-th zero of the Airy function. Indeed, with this change of variables the time integral becomes
\[
 \int_{\RR}\tilde\rho(t)e^{itu} dt
=\check{\tilde\rho}(u).
\]
Hence
\begin{equation}\label{kernel}
\begin{aligned}
 K((a,0),(x,y))
 &=\frac{1}{(2\pi)^{n-1}h^{n-2}} \int_{\RR}\sum_k \check{\tilde\rho}(u) \psi_2(1+hu)\psi_1(\eta_c(k,u))\\
 &\quad\times e_k  \left(a,\frac{\eta_c(k,u)}{h}\right)
e_k  \left(x,\frac{\eta_c(k,u)}{h}\right) \left(\int_{\SS^{n-2}} e^{i\eta_c(k,u)(y\cdot\nu)/h} d\nu\right)
\\
 &\quad\times \eta_c(k,u)^{n-2} \frac{\sqrt{1+z_k(u)}}{1+\frac23 z_k(u)} du.
\end{aligned}
\end{equation}
In particular, \begin{equation}\label{spherical_stuff}
\int_{\SS^{n-2}} e^{i\frac{|\eta|}{h} y \cdot \nu} d\nu=\qty(\frac h{| \eta ||y|})^{{\frac{n-2} 2}} \qty(e^{i\frac{| \eta| | y|} h } \Theta_+\qty(\frac h{ |\eta || y|})+e^{-i\frac{| \eta| | y|} h}  \Theta_-\qty(\frac h{ |\eta || y|})),
\end{equation}

Where $\Theta_\pm$ are classical symbols of order 0.

The following lemma shows that it's enough to consider a bounded region in $x, a, y$.

\begin{lemma}\label{kernel_rapid_decay_in_x,y}
    The kernel satisfies the uniform bounds\[
    |K((a,0),(x,y))|\lleq_N \frac{1}{h^{\frac n 2 + \frac 4 3 }|y|^{\frac {n-2} 2 }}e^{-\frac 1{10 h} (x-1)_+^{3/2}}e^{-\frac 1{10 h}  (a-1)_+^{3/2}}\qty(1+\frac {(|y|-10)_+} h  )^{-N}.
    \]
\end{lemma}
\begin{proof}

    Following \cite{AbramowitzStegun}, if $\zeta\geq 1,$  the Airy function $Ai(-\zeta)$ can be written as: \[
    Ai(-\zeta)=\sum_{\pm}\frac 1 {2i\sqrt \pi \zeta^{1/4}}\qty(e^{\pm i\qty (\frac 2 3  \zeta^{3/2} + \frac \pi 4 )}) p_{\pm}(\zeta),
    \]
    where $p_{\pm}(\zeta)$ are classical symbols of order 0 at infinity.

    Then, from the representation of the kernel \ref{stdker}, we can write each of the summands in the kernel as \begin{align}
        w_k((a,0),(x,y)):&=\frac{1}{(2\pi h)^{n-1}}\iint \int_{S^{n-2}}
e^{\frac{i}{h}\qty(\eta \nu\cdot y+t\qty(\eta\sqrt{1+\omega_k(h/\eta)^{2/3}}-1))}\eta^{n-2}\psi_1(\eta)\notag 
\\
 &\qquad\times
\psi_2  \left(\eta\sqrt{1+\omega_k(h/\eta)^{2/3}}\right)
\tilde\rho(t) e_k  \left(a,\frac{\eta}{h}\right) e_k  \left(x,\frac{\eta}{h}\right)d\nu d\eta dt\notag.
    \end{align}
Define $\tilde \Psi_k(\eta, t, \nu):=\eta^{n-2}\psi_1(\eta)\psi_2\left(\eta\sqrt{1+\omega_k(h/\eta)^{2/3}}\right)
\tilde\rho(t) e_k  \left(a,\frac{\eta}{h}\right) e_k  \left(x,\frac{\eta}{h}\right)$
and let $\tilde \Phi_k(\eta, t, \nu):=\eta \nu\cdot y+t\qty(\eta\sqrt{1+\omega_k(h/\eta)^{2/3}}-1)$.
Then we can decompose each summand of the kernel in four pieces, by adding a function $\psi_3$ in the cutoff, where $\psi_3$ is a smooth function supported in $(1/2, +\infty)$ and such that $1-\psi_3$ is supported in $(-\infty, 3/4).$

Thus we can write \begin{align*}
     w_k&((a,0),(x,y))=\iiint e^{i \tilde \Phi_k} \tilde \Psi_k \psi_3\qty(\frac{\omega_k (h/\eta)^{2/3}  - x }{h^{2/3}})\psi_3\qty(\frac{\omega_k (h/\eta)^{2/3}  - a}{h^{2/3}})d\nu d\eta dt\\
     +&\iiint e^{i \tilde \Phi_k} \tilde \Psi_k \qty(1-\psi_3\qty(\frac{\omega_k (h/\eta)^{2/3}  - x }{h^{2/3}}))\psi_3\qty(\frac{\omega_k (h/\eta)^{2/3}  - a}{h^{2/3}})d\nu d\eta dt\\
     +&\iiint e^{i \tilde \Phi_k} \tilde \Psi_k \psi_3\qty(\frac{\omega_k (h/\eta)^{2/3}  - x }{h^{2/3}})\qty(1-\psi_3\qty(\frac{\omega_k (h/\eta)^{2/3}  - a}{h^{2/3}}))d\nu d\eta dt\\
     +&\iiint e^{i \tilde \Phi_k} \tilde \Psi_k \qty(1-\psi_3\qty(\frac{\omega_k (h/\eta)^{2/3}  - x }{h^{2/3}}))\qty(1-\psi_3\qty(\frac{\omega_k (h/\eta)^{2/3}  - a}{h^{2/3}}))d\nu d\eta dt\\
     =:& w_{k,1}+w_{k,2}+w_{k,3}+w_{k,4}
\end{align*}

Focusing on $w_{k,1}$, notice that we can exploit the representation of the Airy functions to rewrite the integral more explicitly as:

\begin{align}
w_{k,1}((a,0),(x,y)):=\frac 1 {(2\pi h)^{n-1}}\iint \sum_{\bar \veps }e^{\frac i h\Phi_{\bar \veps, y, a, x, k}(\eta, t)}\Psi_{\bar \veps, y, a, x, k}(t, \eta) d \eta d t,\label{very_explicit_w_k}
\end{align}
    where $\bar \veps =(\veps_0, \veps_a, \veps_x) \in \{\pm \}^3$, \begin{align*}
    \Phi_{\bar \veps , y, a, x, k}(t, \eta)=&\eta |y| + t\qty(\eta \sqrt{1+\omega_k (h/\eta)^{2/3}} - 1)\\
    &-\frac 2 3 \veps_x \eta\qty(\omega_k (h/\eta)^{2/3}-x)^{3/2}-\frac 2 3 \veps_a \eta\qty(\omega_k (h/\eta)^{2/3}-a)^{3/2}
    \end{align*}

    and \begin{align*}
\Psi_{\bar \veps, y, a, x, k}(t, \eta)=&|\eta|^{n-2} \qty(\frac h{| \eta ||y|})^{{\frac{n-2} 2}} \Theta_{\eps_0}\qty(\frac h{| \eta ||y|})\psi_1(|\eta|)\psi_2\left(|\eta|\sqrt{1+\omega_k(h/\eta)^{2/3}}\right)\\
&\times \tilde\rho(t)\qty(\omega_k (h/|\eta|)^{2/3}-x)^{-1/4}\qty(\omega_k (h/|\eta|)^{2/3}-a)^{-1/4} \frac{(|\eta|/h)^{1/3}}{|Ai'(-\omega_k)|^2}\\
&\times \psi_3\qty(\frac{\omega_k (h/\eta)^{2/3}  - x }{h^{2/3}})\psi_3\qty(\frac{\omega_k (h/\eta)^{2/3}  - a}{h^{2/3}})\\
&\times b_{\veps_x}\qty(\frac{h}{|\eta| \qty(\omega_k (h/|\eta|)^{2/3}-x)^{3/2}})b_{\veps_a}\qty(\frac{h}{\eta \qty(\omega_k (h/|\eta|)^{2/3}-a)^{3/2}}).
    \end{align*}

Here $b_\veps$ are smooth $C^\infty$ function with bounded derivatives given by the representation of the Airy functions.

    In particular, since $\eta \approx 1$, this is uniformly bounded by \[
    |\Psi_{\bar \veps, y, a, x, k}(t, \eta)|\lleq \qty(\frac h {|y|})^{(n-2)/2}\frac{1}{(h^{2/3})^{1/4}\cdot (h^{2/3})^{1/4}} \cdot \frac 1 {h^{1/3}k^{1/3}}=\frac{h^{\frac n 2 -\frac 5 3 }}{y^{\frac{n-2} 2 } k^{\frac 1 3 }},
    \]
    because $|Ai'(-\omega_k)|\approx k^{1/6}$. Similarly, the derivatives of the amplitude with respect to $\eta$ satisfy $|\partial^N_\eta \Psi|\lleq \frac{h^{\frac n 2 -\frac 5 3 }}{y^{\frac{n-2} 2 } k^{\frac 1 3 }} h^{-\frac 2 3 N}$. On the other hand, notice that $\partial_\eta\qty(\eta\qty(\omega_k (h/\eta)^{2/3}-x)^{3/2})=-x\qty(\omega_k (h/\eta)^{2/3}-x)^{1/2}\geq -1$ and similarly for $a$. Then, if $|y| \geq 10$, we can bound the derivative of the phase as $|\partial_\eta \Phi_{\bar \veps , y, a, x, k}(t, \eta)|\geq |y| -5 |t| - 2\geq |y|/2 $
    since $\eta \approx  1 $, $|t| \leq 1/50 $ and $k\lleq 1/h.$

    Then, integrating by parts in $\eta,$ we can conclude that when $|y| \geq 10$, then for every $N>0$ \[
    |w_k((a,0),(x,y))|\lleq_N \frac{1}{h^{\frac n 2 + \frac 2 3 } k ^{\frac 1 3}|y|^{\frac n 2 -1}}\qty(\frac {h^{1/3}} y )^{N}.
    \]

    Focusing now on $w_{k,2}$, notice that in the support of $1-\psi_3\qty(\frac{\omega_k (h/\eta)^{2/3}  - x }{ h^{2/3}})$, the Airy eigenfunctions $e_k  \left(x,\eta/h\right)$ are positive and its derivative with respect to $\eta$ satisfies the derivative estimate $|\partial_\eta^N e_k  \left(x,\eta/h\right)|\lleq {h^{-1/3 - 2N/3}k^{-1/6}}$, so we can absorb it in the amplitude.

    Moreover, under these assumptions, using the decay of Airy functions, \[
    \qty|e_k  \left(x,\frac{\eta}{h}\right)|\lleq \frac{1}{h^{1/6} k^{1/6} (h^{2/3} +|x-\omega_k (h/\eta)^{2/3}|)^{1/4}} e^{-\frac 2 3  \frac \eta h (x-\omega_k (h/\eta)^{2/3})_+^{3/2}},
    \]
    with similar bounds for derivatives of any order in $\eta$. Since the amplitude of the integral is supported where $\eta \in (1/2, 3/2)$, then the argument in the exponential can be replaced by $-\frac 1 {10 h }(x-1)_+^{3/2}$. A similar argument applies to $w_{k,3}$ and $w_{k,4}$.
    
    In conclusion 
    \[
    |w_k((a,0),(x,y))|\lleq_N \frac{1}{h^{\frac n 2 + \frac 2 3 } k ^{\frac 1 3}|y|^{\frac n 2 -1}}e^{-\frac 1{10 h}  (x-1)_+^{3/2}}e^{-\frac 1{10 h} (a-1)_+^{3/2}}\qty(1+\frac {(|y|-10)_+} h  )^{-N}.
    \]
\end{proof}

\section{Proof of the main theorem}\label{maintheoremproof}

Assuming Proposition \ref{main_prop}, the proof of the main Theorem is a consequence of the following argument adapted from a proof of Stein-Tomas by Bourgain \cite{BourgainST}; see also \cite{Sogge15} for a version of the argument for spectral projector operators for manifolds without boundaries. Although similar in spirit, the key in the argument in \cite{Sogge15} is that the spectral projection kernel in the boundaryless case, satisfies the $L^\infty$ bound $|K_\lambda(z,z')|\lleq \frac{\lambda^{n-1}}{1+(\lambda \dist (z,z'))^{(n-1)/2}}$ (see for example Lemma 5.1.3 in \cite{Sogge_2017_book_cambridge}). In the case with a boundary, it's harder to prove a similar estimate (see Remark \ref{exp_pair_hyp_remark}), therefore we need to introduce the term $K_T$ in the kernel decomposition, that will be bounded using Proposition \ref{main_prop}.

\begin{proposition}\label{nearprop}
    Let $R>0$, define $K_R((x,y), (x',y')):=K((x,y), (x',y'))\psi_4(|y - y'|/R),$ and $\widetilde K_R=\psi(h|D_y|)K_R\psi(h|D_y|),$  for some functions $\psi_4\in C^\infty_c (-1, 1)$, $\psi \in C^\infty_c (1/2,3/2)$ Then 
    \begin{equation}\label{K_Nbound}
\norm{\widetilde K_R}_{L^2\to L^2}\lleq R,
\end{equation}
\end{proposition}

\begin{proof}
Following the a similar approach as in \cite{Sogge15}, let $\beta\in C_0^\infty(\mathbb{R})$ satisfy
\[
\beta(\tau)=1 \text{ for } \tau\in[1/2,2], \qquad \supp \beta\subset(1/4,4).
\]
Then, after integrating by parts in $t$, one has for every $N$,
\[
\norm{\int a(t)e^{it/h}(I-\beta(hP))e^{-itP}dt}_{L^2(\Omega_n)\to L^2(\Omega_n)}
=O(h^{N}),
\]
where $P=\sqrt{-\Delta_n}$. Thus, it suffices to prove \[\norm{\int a(t)e^{it/h} \bigl(e^{-itP}\psi(h|D_y|)f\bigr)dt }_{L^2(\RR^+\times B^{n-1}_R)}
\leq C R^{\frac12}\norm{f}_{L^2(M)},\]
with $e^{-itP}$ replaced by $\beta(Ph)e^{-itP}$.

By a $TT^*$ argument, this reduces to showing that
\begin{align}\label{TTstar}
\norm{\int \psi(h|D_y|)b(t)e^{it/h}\left(\beta(Ph)^2e^{-itP}\right)\psi(h|D_y|)g dt }_{L^2(\RR^+\times B^{n-1}_R)}
\lleq  R\norm{g}_{L^2(\RR^+\times B^{n-1}_R)},
\end{align}
whenever $\supp g\subset \RR\times B^{n-1}(R)$, where $b=a*\overline{a(-\cdot)}$.

The left-hand side of \ref{TTstar} is bounded by
\begin{align*}
&\int_0^{10R} |b(t)| \norm{\psi(h|D_y|)^2\beta(Ph)^2e^{-itP}g}_{L^2}dt + \int_{10R}^\infty |b(t)| \norm{\psi(h|D_y|)^2\beta(Ph)^2e^{-itP}g}_{L^2}dt\\
&= I+II.\notag
\end{align*}

Here the $L^2$ norm is taken in $\RR^+\times B^{n-1}_R$. Since $P$ is self-adjoint under either Dirichlet or Neumann boundary conditions, the propagator $e^{-itP}$ is unitary on $L^2(\Omega_n)$, and hence
\[
\norm{\psi(h|D_y|)^2\beta(Ph)^2e^{-itP}g}_{L^2(\Omega_n)} \leq \norm{g}_{L^2(\Omega_n)}.
\]
Therefore,
\begin{equation}\label{K_NIbound}
I \leq \norm {g}_{L^2} \int_{|t|\leq 10R} |b(t)|dt 
\lleq R \norm{g}_{L^2}.
\end{equation}

Intuitively, to estimate $II$, we can split the kernel into sum over broken geodesics that connect $w$ with $z$ and notice that if $|t|$ is much larger that the length of the geodesic, then the integral cannot have stationary points. More in details, using Lemma 4.1 of \cite{ILP14}: \[
\sup_{y\in B^{n-1}(R)} |(\psi(h|D_y|)^2\beta(Ph)^2e^{-itP})((x,y),(a,0))|
\lleq h^{-n} (1+|t|/h)^{-N}.
\]

On the other hand, if $|x-a|\geq 2|t|$, due to finite speed of propagation,
\[
\sup_{y\in B^{n-1}(R)} |(\psi(h|D_y|)^2\beta(Ph)^2e^{-itP})((x,y),(a,0))|
\lleq h^{-n} (1+|a-x|/h)^{-N}.\]

By Cauchy-Schwarz's inequality and the decay in $|a-x|$, we conclude that
\begin{equation}\label{K_NIIbound}
II \lleq (R/h)^{n-1} \left(\int_{|t|\geq 10R} (1+|t|/h)^{-n}dt\right)\norm{g}_{L^2}\lleq R \norm{g}_{L^2},
\end{equation}
and \ref{K_Nbound} follows from \ref{K_NIbound} and \ref{K_NIIbound}.
\end{proof}

We are now ready to prove the main Theorem. Let $f$ be $L^2$-normalized and set
\[
 A_\alpha:=\{z\in\RR^n:|\psi_1(h|D_y|)\chi_h f(z)|>\alpha\}.
\]
Let $\widetilde \chi_h:=\psi_1(h|D_y|)\chi_h$ and $K:=\psi_1(h|D_y|)\chi_h\chi_h^*\psi_1(h|D_y|)$, now as an $n$-dimensional kernel, with $\psi_1 \in C^\infty_c(5/6,7/6)$. Let $\psi \in C^\infty_c$ equal to 1 in the support of $\psi_1$. 

Let $\tau>0$ be a small parameter (e.g. $ \tau =1/30$ is enough). We are going to split the discussion in two parts, based on the height $\alpha$.

{\bf Case 1: $\alpha \lleq h^{-\frac{n-1} 2  + \tau }$.} Let $H>0$ and $R\geq 0$. We split the kernel in three parts:
\[
 K=K_R+K_S+K_T,
\]
where
\begin{align*}
 K_R((x,y), (x',y'))&=K((x,y), (x',y'))\psi_4(|y - y'|/R),\\
 K_S((x,y), (x',y'))&=(K-K_R)((x,y), (x',y'))\min\{1,H/|(K-K_R)((x,y), (x',y'))|\},\\
 K_T((x,y), (x',y'))&=K((x,y), (x',y'))-K_R((x,y), (x',y'))-K_S((x,y), (x',y')).
\end{align*}
Here $x,x' \in \RR^+$ and $y,y' \in \RR^{n-1}$, and $\psi_4(s)$ is a smooth nonnegative function equal to 1 if $s\leq1$ and 0 if $s\geq 2$.

In particular, the last kernel $K_T$ is supported where the original kernel $K$ is larger than $H$ in absolute value and the distance between $y$ and $y'$ is larger than $R$.

\begin{remark} \label{exp_pair_hyp_remark}

Assuming the exponent-pair hypothesis, it is possible to prove that $K_T=0$ for the appropriate height $H$. Instead, we are going to prove that $K_T$ satisfies an $L^2$ estimate that is good enough.\end{remark}

In order to prove the bound for $K_T$, notice first that we can localize the tangential frequencies near $h^{-1}$ without modifying the original kernel $K$. Indeed, by definition,
\begin{align*}
K=&\psi(h|D_y|)K\psi(h|D_y|)\\ =&\psi(h|D_y|)K_R\psi(h|D_y|)+\psi(h|D_y|)K_S\psi(h|D_y|)+\psi(h|D_y|)K_T\psi(h|D_y|).\\
=:&\widetilde K_R+\widetilde K_S+\widetilde K_T
\end{align*}
Clearly, by definition $
 \norm{K_S}_{L^\infty}\lleq H$, hence $ \norm{\widetilde K_S}_{L^1\to L^\infty}\lleq H$ because \begin{align*}
|\widetilde K_S((x,y)(x'y'))|
=&\left| \frac{1}{(2\pi)^{n-1}}\iint e^{i(y'-s)\cdot \eta} \psi (\eta h )^2  K_S((x,y), (x',s)) d\eta d s\right|\\
\lleq & \norm{K_S}_{L^\infty}\lleq H
\end{align*}

Moreover, using Proposition \ref{nearprop}, we can conclude that \begin{equation}\label{K_Nbound2}
\norm{\widetilde K_R}_{L^2\to L^2}\lleq R,
\end{equation}

Finally, consider $\widetilde K_T$. Its Fourier transform is 
\begin{align*}
 \widehat {\widetilde K}_T((a,0),(x,\eta)) &=\psi(\eta)^2\int_{\RR^{n-1}}e^{-iy\cdot\eta/h}
K_T((a,0),(x,y)) dy
 \\
 &=\psi(\eta)^2\int_R^\infty
\left(\int_{\SS^{n-2}}e^{-ir\omega\cdot\eta/h} d\omega\right)
K_T((a,0),(x,\bar r)) r^{n-2} dr,
\end{align*}
where $\bar r=(r,0,\ldots,0)\in\RR^{n-1}$. 
As in \ref{spherical_stuff}, the angular integral satisfies
\[
 \left|\int_{\SS^{n-2}}e^{-ir\omega\cdot\eta/h} d\omega\right|
 \lleq\left(\frac{h}{r|\eta|}\right)^{(n-2)/2}.
\]
By inserting the $\psi$ cutoff, we guarantee that $|\eta|\approx 1$. Therefore
\begin{align*}
 \left|\widehat {\widetilde K}_T((a,0),(x,\eta))\right|&\lleq\int_R^\infty
\left(\frac{h}{r}\right)^{(n-2)/2}r^{n-2}
\bigl|K_T((a,0),(x,\bar r))\bigr| dr
 \\
 &\lleq\int_R^\infty
\frac{\bigl|(hr)^{(n-2)/2} K((a,0),(x,\bar r))\bigr|^4}{H^3(hr)^{\frac 3 2 (n-2)}} dr.
\end{align*}
Therefore
\begin{align*}
 \int\left|\widehat {\widetilde K}_T((a,0),(x,\eta))\right| dx
 &\lleq\frac{1}{H^3(hR)^{\frac32(n-2)}} \iint\left|(hr)^{(n-2)/2} K((a,0),(x,\bar r))\right|^4 dx dr\\
 &\lleq_\eps \frac{1}{H^3(hR)^{\frac32(n-2)}h^{2+\eps}}
=:T_H(R),
\end{align*}
where $\bar r=(r,0,\ldots,0)\in \RR^{n-1}$.

And exploiting the symmetry of the kernel, we can use the following Lemma to get the $L^2\to L^2$ bound: \[
 \norm{{\widetilde K}_T}_{L^2\to L^2}\lleq T_H(R).
\]

\begin{lemma}
    Given an operator $G$ that acts on a function $f\in C^\infty_c(\RR^{m+n})$ as $Gf(z,w)= \iint_{\RR^{m+n}} \KK(z, z', w-w')f( z', w') dz'dw'$ with $\KK \in L^1(\RR^{2m+n})$ and bounded (in particular, $\KK$ is translation invariant in the variables $w$ and $w'$), then $G$ satisfies the $L^2 \to L^2$ estimate \begin{equation}
        \norm{Gf}_{L^2}\lleq \left(\sup_{z, \eta} \int |\widehat \KK (z, z', \eta)| dz'\right)^{1/2}\left( \sup_{z', \eta} \int |\widehat \KK (z, z', \eta)| dz\right)^{1/2}\norm{f}_{L^2}.
    \end{equation}
    Here $\widehat \KK$ is the Fourier transform of $\KK$ with respect to the last variable.
\end{lemma}
\begin{proof}
    Since the kernel is translation invariant in the variable $w$, then by taking the Fourier transfom inside the integral, we can write: \[
    Gf(z,w)= \iint_{\RR^{m+n}}e^{i w \cdot \eta} \widehat \KK(z, z', \eta) \widehat f(z', \eta) d\eta dz'.
    \]
    In particular, the Fourier transform of the operator with respect to $w$ is \[
    \widehat{Gf}(z,\eta)= \int_{\RR^m} \widehat \KK(z, z', \eta) \widehat f(z', \eta) dz', 
    \]
    hence its $L^2$ norm is \begin{align*}
        \norm{\widehat{Gf}}_{L^2_{z, \eta}}^2&= \iint_{\RR^{m+n}} \left|\int_{\RR^m} \widehat \KK(z, z', \eta) \widehat f(z', \eta) dz'\right|^2  d\eta dz\\
        &\lleq \iint_{\RR^{m+n}} \qty(\int_{\RR^m} |\widehat \KK(z, z', \eta)|dz')\qty(\int_{\RR^m} |\widehat \KK(z, z', \eta)||\widehat f(z', \eta)|^2 dz')d\eta dz\\
        &\lleq\qty(\sup_{z, \eta }\int_{\RR^m} |\widehat \KK(z, z', \eta)|dz') \qty(\iint_{\RR^{m+n}} \qty(\int_{\RR^m} |\widehat \KK(z, z', \eta)|dz) \qty|\hat f (z, \eta)|^2 d\eta dz')\\
        &\lleq \qty(\sup_{z, \eta }\int_{\RR^m} |\widehat \KK(z, z', \eta)|dz') \qty(\sup_{z', \eta }\int_{\RR^m} |\widehat \KK(z, z', \eta)|dz) \norm{\hat f}^2_{L^2_{z, \eta}}
    \end{align*}
and the conclusion follows from Parseval's formula. 
\end{proof}

Then take $g(z)=\mathbf{1}_{A_\alpha}(z)\frac{\widetilde \chi_hf(z)}{|\widetilde \chi_hf(z)|}$.
\begin{align*}
\alpha^2|A_\alpha|^2 &\lleq \qty(\int_{A_\alpha} |\widetilde \chi_h f(z)| dz )^2= \qty(\int \widetilde \chi_h f(z) \overline{g(z)} dz)^2=\qty(\int f(z) \overline{\widetilde \chi_h^\star g(z)} dz)^2\\
&\lleq \qty(\int \widetilde \chi_h^\star g(z)\overline{\widetilde \chi_h^\star g(z)} dz) \norm{f}_{L^2}=|\langle\widetilde \chi_h\widetilde \chi_h^*g,g\rangle|=|\langle(\widetilde K_R+\widetilde K_T)g,g\rangle|+|\langle \widetilde K_Sg,g\rangle|
 \\
 &\lleq R\|g\|_{L^2}^2
+T_H(R)\|g\|_{L^2}^2+H\|g\|_{L^1}^2
 \\
 &=(R+T_H(R))|A_\alpha|+H|A_\alpha|^2.
\end{align*}

In particular, this estimate is true for every $R\geq 0$. 

Then, by choosing $H=R^{-(3n-4)/6}h^{-(3n-2)/6}$, the right hand side becomes $Rh^{-\eps}|A_\alpha| + H |A_\alpha|^2,$ and by optimizing the value of $R$, we can deduce that for every $\eps>0$, \begin{equation}\label{A_alphafinal}
|A_\alpha|\lleq_\eps \frac {1} {h ^{\frac {3n-2}{3n-4}+\eps}\alpha^{ \frac{6n+4}{3n-4} } }.
\end{equation} 

{\bf Case 2: $\alpha > h^{-\frac{n-1} 2  +\tau }$ }

Following a similar version of the argument, fix $R_0= h^{1-\frac 1 {3(n+1)}}$. Once again, we are going to split the kernel in three parts: \[
 K=K_{R_0}+K_S+K_T,
\]
where
\begin{align*}
 K_{R_0}((x,y), (x',y'))&=K((x,y), (x',y'))\psi_4(|y - y'|/R_0),
 \\
 K_S((x,y), (x',y'))&=(K-K_{R_0})((x,y), (x',y'))\min\{1,H/|(K-K_{R_0})((x,y), (x',y'))|\},
 \\
 K_T((x,y), (x',y'))&=K((x,y), (x',y'))-K_{R_0}((x,y), (x',y'))-K_S((x,y), (x',y')).
\end{align*}

Using the same discussion as in the previous case, we can conclude that $\norm{{\widetilde K}_S}_{L^1\to L^\infty}\lleq H$ and $\norm{{\widetilde K}_T}_{L^2\to L^2}\lleq T_H(R_0)$.

Then we are going to further decompose $K_{R_0}$ in two parts:\[
K_{R_0}((x,y)(x', y'))=K_R((x,y)(x', y'))+K_M((x,y)(x', y'))
\]

Here 
\begin{align*}
 K_{R}((x,y), (x',y'))&=K_{R_0}((x,y), (x',y'))\psi_4(|y - y'|/R),
 \\
 K_M((x,y), (x',y'))&=(K_{R_0}-K_{R})((x,y), (x',y')).
\end{align*}

Then we are going to use the $L^\infty$ estimate on the kernel obtained from \ref{2mainth}. In particular, since we are considering $|y-y'|\lleq R_0$, then \[
|K((x,y),(x', y'))|\lleq \frac 1 {h^{\frac{n-1} 2 }|y-y'|^{\frac{n-1} 2 }}.
\]

Similarly to what done before, consider now \begin{align*}
    \widetilde K_R&=\psi(h|D_y|)K_R\psi(h|D_y|)\\
    \widetilde K_M&=\psi(h|D_y|)K_M\psi(h|D_y|)
\end{align*}
so that \[
\widetilde K_{R_0}=\widetilde K_R+\widetilde K_M.
\]

Then, using \ref{nearprop}, we immediately have that $\norm{\widetilde K_R}_{L^2 \to L^2}\lleq R,$ and similarly to what done for $\widetilde K_S$, notice that since $K_M$ is supported in the set where \[
\supp K_M \subset \left\{((x,y),(x', y')) \in \Omega_n\times \Omega_n: R\leq |y-y'|\leq R_0 \right\}
\] then we can bound its $L^\infty$ norm as \[
|K_M((x,y)(x', y'))|\lleq \frac 1 {h^{\frac{n-1} 2 }|y-y'|^{\frac{n-1} 2 }}\lleq \frac 1 {h^{\frac{n-1} 2 }R^{\frac{n-1} 2 }},
\]
therefore, once again, \begin{align*}
|\widetilde K_M((x,y)(x'y'))|
=&\left| \frac{1}{(2\pi)^{n-1}}\iint e^{i(y'-s)\cdot \eta} \psi (\eta h )^2  K_M((x,y), (x',s)) d\eta d s\right|\\
\lleq & \norm{K_M}_{L^\infty}\lleq \frac 1 {h^{\frac{n-1} 2 }R^{\frac{n-1} 2 }}.
\end{align*}

Thus, once again taking $g(z)=\mathbf{1}_{A_\alpha}(z)\frac{\widetilde \chi_hf(z)}{|\widetilde \chi_hf(z)|}$, we can deduce a similar estimate for $|A_\alpha|:$
\begin{align*}
\alpha^2|A_\alpha|^2 &\lleq|\langle\widetilde \chi_h\widetilde \chi_h^*g,g\rangle|=|\langle(\widetilde K_R+\widetilde K_T)g,g\rangle|+|\langle(\widetilde K_M+ \widetilde K_S)g,g\rangle|
 \\
 &\lleq (R + T_H(R_0))|A_\alpha|
+(H+(hR)^{-\frac{n-1} 2 })|A_\alpha|^2.
\end{align*}

Choosing $H=\alpha^{2}/C$ and $R=C h^{-1} \alpha^{-4/(n-1)}$ for some sufficiently large constant $C$, we can absorb the last two terms in the sum on the left hand side. Then, \[
|A_\alpha|\lleq\frac 1 {\alpha^2} (R + T_H(R_0))\leq \frac 1 {\alpha^{\frac{2(n+1)}{n-1}} h } + \frac 1 {\alpha^8h^{\frac 3 2 (n-2) + 2 +\eps} R_0^{\frac 3 2 (n-2)}}
\]
because by definition, $R_0=h^{1-\frac 1 {3(n+1)}}$, therefore, for $\alpha \in (h^{-\frac{n-1} 2 +\tau}, h^{-\frac{n-1}2 }],$, by choosing $R=C h^{-1} \alpha^{-4/(n-1)} $, we can guarantee that it satisfies $R\in [h, R_0]$, if we choose e.g. $\tau\leq 1/30$. Moreover, we can simplify $T_H(R_0)= \alpha^{-8} h^{-\frac 3 2 \frac {2n^2 - n - 2}{n+1} - \eps }.$

Combining the two cases, we can obtain the final estimate for $p_b= \frac {6n+4}{3n-4}<p<8$ by integrating the weak-type estimates. Indeed, we only need to integrate up to $\alpha =h^{-\frac {n-1} 2 }$, since $\norm{\widetilde \chi_h}_{L^2\to L^\infty}\lleq h^{-\frac {n-1} 2 }$, hence, splitting the integral at $\alpha=h^{-\frac {n-1} 2 +\tau},$\begin{align*}
    \norm{\widetilde \chi_h f}_{L^p}^p\lleq& \int_0^{h^{-\frac {n-1} 2 }} \alpha^{p-1} |A_\alpha| d \alpha \\
    \lleq& \int_0^{h^{-\frac {n-1} 2 + \tau  }} \alpha^{p-1} |A_\alpha| d \alpha + \int_{h^{-\frac {n-1} 2 + \tau  }} ^{h^{-\frac {n-1} 2 }} \alpha^{p-1} |A_\alpha| d \alpha\\
    \lleq& \int_0^{h^{-\frac {n-1} 2 + \tau  }} \alpha^{p-1 - p_b} h ^{-\frac {3n-2}{3n-4}-\eps} d \alpha\\&+ \int_{h^{-\frac {n-1} 2 + \tau  }} ^{h^{-\frac {n-1} 2 }} \alpha^{p-1 - \frac {2(n+1)}{n-1} }h^{-1}+ \alpha ^{p-9} h^{-\frac 3 2 \frac {2n^2 - n - 2}{n+1} - \eps}d \alpha\\
    \lleq &h^{\qty(-\frac {n-1} 2+\tau)(p-p_b)-\frac {3n-2}{3n-4}-\eps} + h^{\qty(-\frac {n-1} 2 +\tau) (p-8) -\frac 3 2 \frac {2n^2 - n - 2}{n+1} - \eps} + h^{-\frac{n-1} 2 p +n}\\
    \lleq & h^{\qty(-\frac {n-1} 2 )p +n +\tau(p-p_b)- \eps} + h^{\qty(-\frac {n-1} 2 )p +n+\frac{n-2}{2(n+1)} + (p-8) \tau - \eps}+h^{-\frac{n-1} 2 p +n}
\end{align*}

Then, notice that the first term dominates the second one when $\tau(p-p_b) \leq \frac{n-2}{2(n+1)} + (p-8) \tau $, i.e. when $\tau \leq \frac{3n-4}{36(n+1)}$. This is always verified for $n\geq 3$ if $\tau\leq 1/30$. On the other hand, the first term is dominated by the last one when $\eps $ is small enough depending on $p-p_b>0$. The range $p\geq8$ follows by interpolating with the $L^\infty$ estimate.

For $p=p_b$, from \ref{A_alphafinal} and the trivial $L^2\to L^2$ estimate $\norm{\widetilde \chi_h f}_{L^2}\lleq \norm{ f}_{L^2}$, using Chebycheff, we deduce that for every $\eps>0$,  \[ \norm{\widetilde \chi_h f }_{L^{p_b}}\lleq_\eps h^{-\qty(\frac 2 3  + \frac{ n-2}{2})\qty(\frac 1 2 - \frac 1 {p_b} )-\eps}.
\] 

The conclusion for $2< p< p_b$ follows then by interpolating with the $L^2\to L^2$ estimate.

\section{Proof of Proposition \ref{main_prop}}

\begin{remark}    \label{propositionistrivialifdecay}
Notice that the proposition follows immediately, if one assumes the decay of the kernel like $|K(z, z')|\lleq \frac{\lambda^{n-1}}{(1+\lambda^{(n-1)/2} (\dist(z,z'))^{(n-1)/2})}$ and if we integrate in a ball of radius 1. For example, one such kernel is the one of the spectral projection operator for manifolds without boundaries. Indeed, setting $a-x= \tau \cos \theta$ and $r=\tau \sin \theta$: 

\begin{align*}
    \iint &\left| (hr)^{\frac {n-2} 2 } K((a,0),(x,\bar r))\right|^4 dx dr\\
    &\lleq \iint \left| \qty(\frac r\lambda)^{\frac {n-2} 2 } \frac{\lambda^{n-1}}{(1+\lambda^{(n-1)/2} ((a-x)^2 + r^2)^{(n-1)/4})}\right|^4 dx dr\\
    &= \iint \left| \qty(\frac {\tau \sin \theta} \lambda)^{\frac {n-2} 2 } \frac{\lambda^{n-1}}{(1+(\lambda \tau )^{(n-1)/2})}\right|^4 \tau d\theta d\tau \\
    &\lleq \int_0^{1/\lambda} \tau^{2n-3}\lambda^{2n} d\tau  + \int_{1/\lambda}^1 \frac{\lambda^2}{\tau} d \tau\\
    &\lleq \lambda^{2}\log \lambda.
\end{align*}

\end{remark}

The proof of Proposition \ref{main_prop} is a consequence of the next lemma:

\begin{lemma}\label{main_lemma}
Let $I$ be a bounded interval and $M \in 2^\NN$, $M\lleq 1/h$ be a dyadic parameter. Then, for every $\eps>0$, given a sequence of complex values $(c_k)_{k=M+1}^{2M}$, we can bound the integral
\begin{equation}
S_M:=\int_I \int_{\RR^+} \left|\sum_{k=M+1}^{2M}c_k e^{iy\eta_c(k,u)/h}e_k  \left(x,\frac{\eta_c(k,u)}{h}\right)\right|^4 dx dy\lleq_\eps\frac{M^{1/3}}{h^{2/3+\eps}}\sum_{k=M+1}^{2M}|c_k|^4.
\end{equation}
\end{lemma}

Assuming the Lemma, the proof of Proposition \ref{main_prop} in two dimensions follows by taking \[
c_k=c_k(u)=e_k  \left(a,\frac{\eta_c(k,u)}{h}\right)\cdot \psi_1(\eta_c(k,u)) \frac{\sqrt{1+z_k(u)}}{1+\frac23 z_k(u)}
\]

and use the estimate
\begin{equation}\label{airy_estimate}
 \left|e_k  \left(a,\frac{\eta}{h}\right)\right|^4\lleq\frac{1}{k^{2/3}h^{2/3}(h^{2/3}+|a-z_k|)}.\end{equation}

 Since $|z_k-z_{k-1}|\approx k^{-1/3}h^{2/3}$, we can deduce that the $\ell^4$ sum of the Airy eigenfunctions satisfies\[
 \sum_{k=M+1}^{2M} \left|e_k  \left(a,\frac{\eta}{h}\right)\right|^4\lleq \frac 1 {M^{2/3} h^{2/3}} \frac {M^{1/3}}{h^{2/3}}\log M=\frac{1}{M^{1/3}h^{4/3}}\log M.
 \]

Finally, summing the dyadic pieces, we can conclude using Minkowski on the integration in $u$:
\begin{align*}
&\iint_{I \times \RR^+}\bigl|K((a,0),(x,y))\bigr|^4 dx dy\\
&\lleq_\eps\!\! \int \frac {|\widehat{\tilde \rho}(u)||\psi_2(1+hu)|^4} {h^\eps}\!\!\!\!\!\!\sum_{\substack{M\ \mathrm{dyadic}\\1\leq M\lleq 1/h}}\!\iint_{I \times \RR^+}\left|\sum_{k=M+1}^{2M}\!\! \!\!\!c_k(u) e^{iy\eta_c(k,u)/h}e_k(x, \eta_c(k,u)/h) \right|^4 \!\! \! dxdydu\\
&\lleq_\eps \qty(\int|\widehat{\tilde\rho}(u)|du)\sum_{\substack{M\ \mathrm{dyadic}\\1\leq M\lleq h^{-1}}}\frac{M^{1/3}}{h^{2/3+2\eps }} \frac{1}{M^{1/3}h^{4/3}}\log M
\\
&\lleq_\eps\frac{1}{h^{2+3\eps}}.
\end{align*}

Outside the compact interval $I$ we can use Lemma \ref{kernel_rapid_decay_in_x,y}) to get the conclusion. A slightly more delicate argument is required to handle the higher dimensional case. We separate two cases: the integration for $r\lleq h$ and for $r\ggeq h$.

For every $M+1\leq j \lleq 2M$, $M$ dyadic and $1\leq M \lleq 1/h$, define \[
R_j^\pm =R_j^\pm (x,r,u):= \sum_{k=M+1}^j c_k e^{\pm ir\eta_c(k,u)/h}e_k\left(x,\frac{\eta_c(k,u)}{h}\right).
\]

where $c_k$ is the same as in the two dimensional case, up to a factor $\eta(k,u)^{(n-2)/2}\approx 1$. If $r\lleq h$, notice that \begin{align*}
    &\iint_{[0,Ch]\times \RR^+} |(hr)^{(n-2)/2}K((a,0), (x,\bar r)|^4 dxdr\\
    &\lleq \int |\widehat{\tilde \rho}(u)|\frac 1 {h^{\eps}}\sum_\pm \sum_{\substack{M\ \mathrm{dyadic}\\1\leq M\lleq h^{-1}}} \iint_{[0,Ch]\times \RR^+}\qty| \qty(\frac{r}{h})^{\frac{n-2}2}\int_{\SS^{n-2}} R_{2M}^\pm(x, \bar r\cdot \theta, u) d\theta |^4 dxdrdu\\
    &\lleq \frac 1 {h^{\eps}}\sum_\pm \sum_{\substack{M\ \mathrm{dyadic}\\1\leq M\lleq h^{-1}}}\int |\widehat{\tilde \rho}(u)|\iint_{[-Ch,Ch]\times \RR^+}\qty|R_{2M}^{\pm}(x, r, u) |^4 dxdr du\lleq \frac{1}{h^{2+\eps}}
\end{align*}
where the first inequality is due to Minkowski, and the last one comes from Lemma \ref{main_lemma}.

When $r\ggeq h$, we can exploit the asymptotics of the spherical integration $\Theta_\pm$. This is necessary because they have arguments dependent on $r$, so we can't absorb it into $c_k$ immediately. 

Then, \begin{align*}
    &\iint\left| \sum_{k=M+1}^{2M}\sum_\pm \Theta_\pm\qty(\frac{h}{r\eta_c(k,u)})c_k e^{ir\eta_c(k,u)/h}e_k\left(x,\frac{\eta_c(k,u)}{h}\right)\right|^4 dx dr\lleq \\
    &\lleq\iint  \sum_\pm \left|\Theta_\pm\qty(\frac{h}{r\eta_c(2M,u)})R_{2M}^\pm\right|^4dxdr+\\
    &\ \ \ \ +\iint \sum_\pm \left|\sum_{j=M+1}^{2M-1}R_j^\pm\qty(\Theta_\pm\qty(\frac{h}{r\eta_c(j,u)})-\Theta_\pm\qty(\frac{h}{r\eta_c(j+1,u)}))\right|^4dxdr\\
    &\lleq \sum_{\pm }\norm{R_{2M}}_{L^4_{x,r}}^4\qty|\Theta_\pm\qty(\frac{h}{r\eta_c(2M,u)})|^4   \\
    & \ \ \ \ + M^4\sup_j \norm{R_j^\pm}_{L_{x,r}^4}^4\sup_{M+1\leq j\leq 2M-1}\sup_r\qty(\qty|\Theta_\pm\qty(\frac{h}{r\eta_c(j,u)})-\Theta_\pm\qty(\frac{h}{r\eta_c(j+1,u)})|)^4.
\end{align*}

Since $\Theta_\pm$ is a symbol of order 0, we can bound the difference between consecutive arguments using the derivative inequality $|\Theta_\pm'(\tau)|\lleq 1/\tau$:

\begin{align*}
    \qty|\Theta_\pm\qty(\frac{h}{r\eta_c(j,u)})-\Theta_\pm\qty(\frac{h}{r\eta_c(j+1,u)})|&\lleq \frac{r \eta_c(j,u)}{h}\qty|\frac{h}{r\eta_c(j,u)}-\frac{h}{r\eta_c(j+1,u)}|\lleq  \frac{h^{2/3}}{M^{1/3}}.
\end{align*}

The conclusion is a consequence of two dimensional version of the argument and Lemma \ref{main_lemma}. Indeed, using Hölder, \begin{align*}
    &S_M\lleq (1+M^{8/3}h^{8/3})\sum_\pm \sup_j \norm{R_j^\pm}_{L^4_{x,r}}^4.
\end{align*}
Thus, we can apply Minkowski to integrate in $u$, followed by the two dimensional version of the argument to reach the conclusion, since $M\lleq 1/h$.

\begin{proof}[Proof of Lemma \ref{main_lemma}]

Let $p_k(x,y,u):= c_k(u) e^{iy\eta_c(k,u)/h}e_k(x, \eta_c(k,u)/h)$. Then we are considering the integral \[S_M=\iint_{I \times \RR^+}\left|\sum_{k=M+1}^{2M} p_k(x,y,u) \right|^4dxdy.
\]

Let $\delta$ be a dyadic parameter between $\delta \in [M^{-1/2}, 1]$. For every $x$, define the sets:\begin{align*}
    A_M(x)&:= \{k\in [M+1, 2M]\cap \ZZ:|x-z_k|\leq h^{2/3}M^{1/6}\}\\
    B_M(x)&:= \{k\in [M+1, 2M]\cap \ZZ:x-z_k\geq h^{2/3}M^{1/6}\}\\
    C_{M,\delta}(x)&:=\{k\in [M+1, 2M]\cap \ZZ:c_1 h^{2/3}M^{2/3}\delta \leq z_k-x\leq c_2 h^{2/3}M^{2/3}\delta \}
\end{align*}
Then, naturally we can divide the summation as \begin{align*}
    &\iint_{I \times \RR^+}\left|\sum_{k=M}^{2M} p_k(x,y,u) \right|^4dxdy\lleq \\
    &\lleq \iint_{I \times \RR^+}\left|\sum_{k\in A_M(x)} p_k \right|^4 + \left|\sum_{k\in B_M(x)} p_k \right|^4+(\log M)^3\sum_{\delta}\left|\sum_{k\in C_{M,\delta}(x)} p_k\right|^4dxdy.
\end{align*}
Then we treat the three regions separately.

\textbf{The region $|x-z_k|\lleq h^{2/3}M^{1/6}$.}
Notice that $\#A_M(x) \lleq M^{1/2}$ and that
\[
|\eta_c(k,u)-\eta_c(k-1,u)|\approx \frac{h^{2/3}}{M^{1/3}}.
\]

Expanding the $y$ integral of the square of the function we obtain: \begin{align*}
\int_I&\left|\sum_{k\in A_M(x)}b_k e^{iy\eta_c(k,u)/h}\right|^2 dy\\
&\lleq  |I|\sum_{k \in A_M(x)} |b_k|^2+\sum_{k\neq j \in A_M(x)}\Re (b_k\bar b_j) \left|\sin\qty(\frac{(\eta(k) - \eta(j))|I|}{h}) \right|\frac {h}{|\eta(k) - \eta(j)|} \\
&\lleq |I|\sum_{k \in A_M(x)} |b_k|^2 + \sum_{k\neq j \in A_M(x)}\frac{|b_k||b_j| h^{1/3}M^{1/3}}{|k - j|}\\
&\lleq M^\eps \sum_{k \in A_M(x)} |b_k|^2
\end{align*}
where $b_k = c_k e_k  \left(x,\frac{\eta_c(k,u)} h\right)$. Thus, we can estimate the $L^4$ bound with Hölder:
\begin{align*}
 \int_I\left|\sum_{k\in A_M(x)}b_k e^{iy\eta_c(k,u)/h}\right|^4 dy
 &\leq\sup_{y\in I}\left|\sum_{k\in A_M(x)}b_k e^{iy\eta_c(k,u)/h}\right|^2\int_I\left|\sum_{k\in A_M(x)}b_k e^{iy\eta_c(k,u)/h}\right|^2 dy\\
 &\lleq M^{1/2+\eps }\left(\sum_{k\in A_M(x)}|b_k|^2\right)^2
 \lleq M^{1+\eps}\sum_{k\in A_M(x)}|b_k|^4.
\end{align*}

The conclusion follows by integrating in $x$, since from \ref{airy_estimate}, we know that the $L^4_x$ norm of the eigenfunctions satisfies: \[
\int_0^\infty|e_k(x,\eta_c(k,u)/h)|^4 dx\lleq (hk)^{-2/3}\log(1/h).
\]

\textbf{The region $x-z_k>h^{2/3}M^{1/6}$.}
In this region, the Airy functions have exponential decay. Indeed, recall that $Ai(\zeta)\lleq \zeta^{-1/4}e^{-\frac 2 3 \zeta^{3/2}} $ for $\zeta>0,$ thus under these assumptions, $|e_k(x,\eta_c(k,u)/h)|\lleq \frac{1}{(hM)^{1/6}}\frac 1 {(x-z_k)^{1/4}}e^{-\frac 2 {3h} \eta_c(k,u)(x-z_k)^{3/2}} $. Therefore,\begin{align*}
    \int_I\int_{z_k+h^{2/3}M^{1/6}}^\infty|p_k|^4dxdy \lleq&\int_I\int_{z_k+h^{2/3}M^{1/6}}^\infty  |c_ke_k(x,\eta_c(k,u)/h)|^4dx dy \\
    &\lleq \int_{z_k+h^{2/3}M^{1/6}}^\infty \frac{|c_k|^4e^{-\frac 2 {3h} \eta_c(k,u)(x-z_k)^{3/2}}}{(hM)^{2/3} (x-z_k)} dx\\
    &\lleq \frac{|c_k|^4}{(hM)^{2/3}}e^{-cM^{1/4}}.
\end{align*}

But $\#B_M(x) \lleq M$, thus we can use Hölder to obtain:\[
\iint_{I \times \RR^+}\left|\sum_{k \in B_M(x)}p_k\right|^4 dxdy\lleq \iint_{I \times \RR^+}M^3\qty(\sum_{k \in B_M(x)}|p_k|^4 )dxdy\lleq \frac{M^3}{(hM)^{2/3}}e^{-cM^{1/4}}\sum_k |c_k|^4.
\]

\textbf{The region $z_k-x\approx(hM)^{2/3}\delta$ for some dyadic parameter $\delta>M^{-1/2}$}. Notice that since $M\lleq 1/h$ then the integration over $x$ that is relevant for this region is contained in the interval $[0,C]$ for some finite constant $C$, independent of $h$ and $\delta$. Then, we can divide this region into rectangles $Q_r^\star:=[c_3(hM)^{2/3}\delta r,c_3(hM)^{2/3}\delta(r+1)]\times I$, for an integer parameter $r$ in the range $0\leq r\lleq(hM)^{-2/3}\delta^{-1}$.

Without loss of generality, instead of integrating with the sharp cutoff $k\in C_{M,\delta}(x)$, we are going to consider the integral\begin{align*}
&\iint_{\mathbb R_+\times I}\left|\sum_{k=M+1}^{2M}
\psi\left(\frac{z_k-x}{(hM)^{2/3}\delta}\right)p_k(x,y,u)
\right|^4dxdy\\
&\qquad\leq\sum_r\iint_{\mathbb R^2}\chi_r(x)\chi_I(y)\left|\sum_{k\in C^\star_{M,\delta,r}}
\psi\qty(\frac{z_k-x}{(hM)^{2/3}\delta})p_k(x,y,u)\right|^4dxdy.
\end{align*}
where $0\leq\psi\in C^\infty_c$, $0\leq \chi_I\in C_c^\infty(\mathbb R)$ is a smooth function equal to $1$ in $I$, and $\chi_r(x)$ is a smooth partition of unity of $[0,C]$, subject to (a small enlargement of) $Q_r^\star$, and $|\partial_x^{(N)}\chi_r(x)|\lleq_N \qty((hM)^{2/3}\delta)^{-N},$ and for every fixed $r$, the set $C^\star_{M,\delta,r}$ is defined as the subset of $C_{M,\delta}$ relevant for the rectangle $Q_r^\star$:
\[
C^\star_{M,\delta,r}:=\qty{k\in[M+1,2M]\cap\mathbb Z:\supp\chi_r\cap\supp\psi\qty(\frac{z_k-\cdot}{(hM)^{2/3}\delta})
\neq\emptyset}.
\]
If $c_3$ is sufficiently small, $z_k-x\approx (hM)^{2/3}\delta$ for every $x\in\supp \chi_r$ and $k\in C^\star_{M,\delta,r}$.

Then, for a fixed $r$, for every $x\in\supp\chi_r$ and $k\in C^\star_{M,\delta,r}$ there exists symbols of order 0 at infinity $\tilde b_{\pm,k}$ such that we can represent the Airy function as
\[
e_k\left(x,\frac{\eta_c(k,u)}h\right)=\frac{1}{(hM)^{1/3}\delta^{1/4}}\sum_\pm\tilde b_{\pm,k}(x) e^{\pm\frac{2i}{3}\frac{\eta_c(k,u)}h(z_k-x)^{3/2}}.
\]
And similarly for $i,j,\ell\in C^\star_{M,\delta,r}$ (see \cite{AbramowitzStegun}). After absorbing $c_k$, the prefactor, and the amplitudes into $b_{k,\pm}$, the integral becomes
\[
\sum_r\iint_{\mathbb R^2}\chi_r(x)\chi_I(y)\left|\sum_{k\in C^\star_{M,\delta,r}}\sum_\pm b_{k,\pm}(x)\exp\left(\frac{i\eta_c(k,u)}h\left(y\pm \frac 2 3(z_k-x)^{3/2}\right)\right)\right|^4dxdy.
\]
Let
\[
s_k:=\frac{\eta_c(k,u)}{(Mh)^{2/3}\delta},\qquad |s_{k+1}-s_k|\approx\frac1{M\delta}.
\]
Let $x_0=\inf\supp\chi_r$.
It is useful to normalize all the variables as follows:
\begin{align*}
y&=(hM)^{1/3}\delta^{1/2}Y,\\
x&=x_0+(hM)^{2/3}\delta X,\\
z_k&=x_0+(hM)^{2/3}\delta Z(s_k).
\end{align*}
Thus $|X|,|Z(s_k)|\lleq1$ because of the division in rectangles and
$|X-Z(s_k)|\approx 1$ by definition of the region.
Moreover, $|s_i-s_k|\lleq 1$ for $i,k\in C^\star_{M,\delta,r}$.
We can write the phase as
\begin{align*}
\frac{\eta_c(k,u)}h\qty(y\pm\frac 2 3 (z_k-x)^{3/2})&=M\delta^{3/2}\qty(Ys_k\pm \frac 2 3\eta_c(k,u)\bigl(Z(s_k)-X\bigr)^{3/2}).
\end{align*}
For a fixed sign, write
\[
\Phi(X,Y,s_k)=Ys_k\pm \frac 2 3\eta_c(k,u)\qty(Z(s_k)-X)^{3/2}.
\]
Without loss of generality, we can to treat the two signs $\pm$ separately. In the following discussion we are going to take the negative sign, but the same applies to the positive one. Denote the resulting amplitudes by $d_k$. In these variables the cutoff weights have uniformly bounded derivatives, and
\[
|\partial_X^{(N)} d_k(X)|\lleq_N\frac{|c_k|}{(hM)^{1/3}\delta^{1/4}}.
\]

Define
\[
H_{ijk\ell}(X,Y)=\Phi(X,Y,s_i)+\Phi(X,Y,s_j)-\Phi(X,Y,s_k)-\Phi(X,Y,s_\ell).
\]

Then expanding the fourth power,
\begin{align}
&\sum_r\iint_{\mathbb R^2}\chi_r(x)\chi_I(y)\left|\sum_{k\in C^\star_{M,\delta,r}}b_{k,-}(x)e^{\frac{i\eta_c(k,u)}h(y- \frac 2 3 (z_k-x)^{3/2})}\right|^4dxdy\notag\\
&=\sum_r\sum_{i,j,k,\ell\in C^\star_{M,\delta,r}}\iint_{\mathbb R^2}
\chi_r\left(x_0+(hM)^{2/3}\delta X\right)\chi_I\left((hM)^{1/3}\delta^{1/2}Y\right)\notag\\
&\qquad \qquad \qquad \qquad \times d_i d_j\overline{d_kd_\ell}
\exp\qty(iM\delta^{3/2}H_{ijk\ell}(X,Y))
hM\delta^{3/2} dXdY\notag\\
&\label{definition_of_T_ijkl}=: \sum_r\sum_{i,j,k,\ell\in C^\star_{M,\delta,r}}
|I|(hM)^{2/3}\delta T_{ijk\ell}.
\end{align}

By symmetry, without loss of generality we can assume that
$s_i\geq s_\ell\geq s_k$. Then we claim that:
\[
\partial_Y H_{ijk\ell}=s_i+s_j-s_k-s_\ell,
\]
and
\[
|\partial_X H_{ijk\ell}|\ggeq |s_i-s_k||s_i-s_\ell|-c|s_i+s_j-s_k-s_\ell|.
\]
The identity on $\partial_Y H_{ijk\ell}$ is immediate. The estimate on $\partial_X H_{ijk\ell}$ follows by a direct computation.
Let $\Phi_k':=\partial_X\Phi(X,Y,s_k)$. Notice first that
\begin{align*}
\Phi_k'=\eta_c(k,u)\qty(Z(s_k)-X)^{1/2}=\qty(\frac{(1+hu)^2}{(Mh)^{2/3}\delta}-(1+x)(Mh)^{2/3}\delta s_k^2)^{1/2}\approx1.
\end{align*}
Thus,
\begin{align*}
\Phi_i'-\Phi_k'=\frac{(1+x)(Mh)^{2/3}\delta(s_k^2-s_i^2)}{\Phi_i'+\Phi_k'}\approx s_k-s_i
\end{align*}
because $\Phi_i'\approx1$ and $s_i(1+x)(Mh)^{2/3}\delta\approx1$. Moreover, we can rewrite the derivative of $H_{ijk\ell}$ as:
\begin{align*}
(\Phi_j'&-\Phi_i' +\Phi_k'+\Phi_\ell')\cdot\partial_X H_{ijk\ell}=(\Phi_j'-\Phi_i' +\Phi_k'+\Phi_\ell')(\Phi_i'+\Phi_j' -\Phi_k'-\Phi_\ell')\\
=& -2(\Phi_i'-\Phi_k')(\Phi_i'-\Phi_\ell')+\Phi_i'^2+\Phi_j'^2-\Phi_k'^2-\Phi_\ell'^2\\
=& -2(\Phi_i'-\Phi_k')(\Phi_i'-\Phi_\ell')-(1+x)(Mh)^{2/3}\delta(s_i^2+s_j^2-s_k^2-s_\ell^2),
\end{align*}
where the both identities follow from a direct computation.

Notice then that $(1+x)(Mh)^{2/3}\delta(s_i^2-s_k^2)=O(s_i-s_k)$,
and using once again the identity
\[
s_i^2+s_j^2-s_k^2-s_\ell^2=2(s_i-s_k)(s_i-s_\ell) +(s_j+s_k+s_\ell-s_i)(s_i+s_j-s_k-s_\ell),
\]
after observing that $(s_i-s_k)(s_i-s_\ell)\geq0$ using the assumptions $s_i\geq s_\ell\geq s_k$, implies that we can bound
\[
(1+x)(Mh)^{2/3}\delta(s_i^2+s_j^2-s_k^2-s_\ell^2)\geq-c|s_i+s_j-s_k-s_\ell|.
\]
Hence, after dividing the previous expression by $\Phi_j'-\Phi_i' +\Phi_k'+\Phi_\ell'\approx 1 $ we deduce that the derivative is bounded by
\[
|\partial_X H_{ijk\ell}|\ggeq |(s_i-s_k)(s_i-s_\ell)|-c|s_i+s_j-s_k-s_\ell|.
\]
Moreover, we can apply a similar argument for the higher derivatives and deduce that
\[
|\partial_X^{(N)} H_{ijk\ell}|\lleq_N |s_i-s_k||s_i-s_\ell|+|s_i+s_j-s_k-s_\ell|.
\]
Let
\[
D_{M,\delta,r}:=\left\{(i,j,k,\ell)\in(C^\star_{M,\delta,r})^4:c|s_i+s_j-s_k-s_\ell|+|s_i-s_\ell||s_i-s_k|\leq\frac{c}{h^\eps M\delta^{3/2}}\right\}.
\]
In the complementary region $(C^\star_{M,\delta,r})^4\setminus D_{M,\delta,r}$
then either:
\[
|s_i+s_j-s_k-s_\ell|\geq\frac1{2h^\eps M\delta^{3/2}} \qquad\text{or}\qquad |s_i-s_\ell||s_i-s_k|\geq\frac{c}{2h^\eps M\delta^{3/2}},
\]
thus, integrating by parts, we can deduce that for each
$(i,j,k,\ell)\in(C^\star_{M,\delta,r})^4\setminus D_{M,\delta,r}$, the contribution is $O(h^\infty)$.

On the other hand, fixed $i\neq k$, the number of pairs $(j,\ell)$ such that
$(i,j,k,\ell)\in D_{M,\delta,r}$ are
\[
\#\{(j,\ell):(i,j,k,\ell)\in D_{M,\delta,r}\} \lleq 1+\frac{1}{h^{2\eps}M^2\delta^3|s_i-s_k|}(M\delta)^2,
\]
where the factor $(M\delta)^2$ comes from the spacing between consecutive $s_k$: $|s_k-s_{k-1}|\approx1/(M\delta)$.

Using symmetry and the arithmetic-geometric mean inequality
\[
2|d_i d_j\overline{d_kd_\ell}|\leq|d_i d_k|^2+|d_jd_\ell|^2,
\]

Then we can conclude
\begin{align*}
\sum_r\sum_{\substack{i,j,k,\ell\in C^\star_{M,\delta,r}\\ i\neq k}}
|T_{ijk\ell}|&\lleq O(h^\infty)+\sum_r\sum_{\substack{(i,j,k,\ell)\in D_{M,\delta,r}\\i\neq k}}|T_{ijk\ell}|\\
&\lleq O(h^\infty)+\frac{(M\delta)^3}{h^{2\eps}M^2\delta^3}\log(M)
\sum_r\sum_{k\in C^\star_{M,\delta,r}}\norm{d_k}_\infty^4\\
&=O(h^\infty)+M\log(M)h^{-2\eps}\sum_r\sum_{k\in C^\star_{M,\delta,r}}\norm{d_k}_\infty^4.
\end{align*}

If $i=k$, then $\ell=k=i$, thus the only relevant condition for the
quadruple $(k,j,k,k)$ to be in $D_{M,\delta,r}$ is that $|s_k-s_j|\leq h^{-\eps}M^{-1}\delta^{-3/2}$, and, given the spacing between consecutive $s_k$, we conclude that the number of indices $j$ that give a nontrivial contribution to the sum is less than $h^{-\eps}\delta^{-1/2}$.
Then, similarly to what done above,

\begin{align*}
\sum_r\sum_{\substack{j,k\in C^\star_{M,\delta,r}\\ (k,j,k,k)\in D_{M,\delta,r}}}|T_{kjkk}|&\lleq\frac1{h^\eps\delta^{1/2}}
\sum_r\sum_{k\in C^\star_{M,\delta,r}}\norm{d_k}_\infty^4\\
&\leq h^{-\eps}M^{1/4}\sum_r\sum_{k\in C^\star_{M,\delta,r}}\norm{d_k}_\infty^4,
\end{align*}
because we chose $\delta\geq M^{-1/2}$. To conclude, notice that
\[
\norm{d_k}_\infty\lleq \frac{|c_k|}{(hM)^{1/3}\delta^{1/4}}.
\]
For each fixed $k$, only $O(1)$ values of $r$ satisfy
$k\in C^\star_{M,\delta,r}$, since the smooth dyadic factor is supported in an $x$-interval of length $O((hM)^{2/3}\delta)$. Hence
\[
\sum_r\sum_{k\in C^\star_{M,\delta,r}}\norm{d_k}_\infty^4 \lleq\frac1{(hM)^{4/3}\delta}\sum_{k=M+1}^{2M}|c_k|^4.
\]
Then, substituting everything into \ref{definition_of_T_ijkl},
\[
S_M\lleq\frac{M^{1/3}}{h^{2/3+3\eps}} \sum_{k=M+1}^{2M}|c_k|^4.
\]
\end{proof}

\section{Proof of Theorem \ref{2mainth}}\label{small_y_section}

Let $\Lambda=h^{1/2} y^{-3/2}\in (0, 1/h)$. Consider a smooth function $\upsilon\in C^{\infty}$such that that $\upsilon=1$ in $(-\infty, 1)$ and $\upsilon=0$ in $(2, \infty)$. Then,\begin{equation}\label{lambdasplit}
    K=\sum_k w_k= \sum_k \upsilon(\omega/\Lambda^{2/3}) w_k + \sum_k (1-\upsilon(\omega/\Lambda^{2/3})) w_k.
\end{equation}

We are going to treat the two sums separately. The first sum will be estimated by using the decay of the Airy function, while for the second one, we are going to use the Airy-Poisson summation formula \ref{AiryPoisson}:\[
\sum_k\frac{1-\upsilon(\omega_k/\Lambda^{2/3})}{L'(\omega_k)} =\frac 1 {2\pi}\sum_N \int \qty(1-\upsilon(\omega/\Lambda^{2/3}))e^{-iNL(\omega)}d\omega.
\]

\subsection{Tangential initial directions}\label{ksmall}

To handle the first summation in \ref{lambdasplit}, notice that we only need to consider $k\lleq \Lambda=h^{1/2}y^{-3/2}.$ To get the final estimate, we are going to use the following Lemma: 

\begin{lemma}\label{sumboundsmall}
Given an integer $L\geq 1$, the following bound holds:
\begin{align}
    \qty|\sum_{1\leq k\leq L}w_k|\lleq \min\left\{\frac 1 {(h|y|)^{(n-2)/2}}\frac{L^{1/3}} { h^{2/3}},\frac{L^{1/3}}{h^{n-\frac 4 3}}\right\} .
\end{align}
\end{lemma}
  
\begin{proof}
From the explicit expression of $w_k$ as an oscillatory integral \ref{very_explicit_w_k}, after estimating the integration over $\SS^{n-2}$ as done in \ref{spherical_stuff}, we can bound the sum of the integrals as \begin{align*}
    &\sum_{k=1}^L|w_k|\lleq \frac 1 {(h|y|)^{\frac{n-2} 2 }}\sum_{k=1}^L\int |\widehat{\tilde\rho}(u)||\psi_2(1+hu)|  |e_k(a, \eta_c(k,u)) e_k(x, \eta_c(k,u)) |du \\
    &\lleq \frac 1 {(h|y|)^{\frac{n-2} 2 }}\int|\widehat{\tilde\rho}(u)|\psi_2(1+hu) \qty(\sum_{k=1}^L|e_k(a, \eta_c(k,u))|^2)^{1/2}\qty(\sum_{k=1}^L|e_k(x, \eta_c(k,u))|^2)^{1/2} du
    \end{align*}

    Recall that, by using the decay properties of the Airy functions, \[
    |e_k(x,\eta_c(k,u)/h)|^2\lleq \frac 1{h^{2/3}k^{1/3}}\frac 1 {(1+|\omega_k - x (\eta_c(k,u)/h)^{2/3}|)^{1/2}}
    \]

    Then, for a fixed $x$, splitting the sum into a finite number of sums where the function $g:k\mapsto \frac 1{h^{2/3}k^{1/3}}\frac 1 {(1+|\omega_k - x (\eta_c(k,u)/h)^{2/3}|)^{1/2}} $ is monotone, notice that when $k-j$ increases, than $\eta_c(k,u)-\eta_c(j,u)$ decreases, thus \[
    \qty|\qty(\omega_k - x (\eta_c(k,u)/h)^{2/3}) - \qty(\omega_j - x (\eta_c(j,u)/h)^{2/3})|\geq |\omega_k - \omega_j|
    \] 
    Thus, splitting in dyadic pieces, in each of the intervals where the function $g$ is monotone, \[
    \sum_{k=M}^{2M}|e_k(x,\eta_c(k,u)/h)|^2\lleq \sum_{k=M}^{2M} \frac 1 {h^{2/3}k^{1/3}}\frac 1 {(1+(k-M)/M^{1/3})^{1/2} }\lleq M^{1/3}h^{-2/3}
    \]
    thus, after summing up the dyadic pieces and integrating in $u$, we can conclude that \[\qty|\sum_{1\leq k\leq L}w_k|\lleq \frac 1 {(h|y|)^{\frac{n-2}2}}\frac1 { h^{2/3}} L^{1/3}.\]

    On the other hand, we can estimate the integration over $\SS^{n-2}$ trivially by a constant: \[
    \left|\int_{\SS^{n-2}} e^{i\frac{|\eta|}{h} y \cdot \nu} d\nu\right|\leq |\SS^{n-2}|,
    \]
    thus, using the same argument one concludes that \[
    \sum_{k=1}^L|w_k|\lleq \frac 1 {h^{n-2}} \frac {L^{1/3}} {h^{2/3}}.
    \]
\end{proof}
As a corollary, by taking $L=\Lambda=h^{1/2}y^{-3/2}$ in Lemma \ref{sumboundsmall}, we deduce that \[\sum_k \upsilon(\omega_k/\Lambda^{2/3}) |w_k|\lleq \frac 1 {(h|y|)^{\frac{n-1} 2 }}.\]
And by taking $L=C/h$, the second bound implies immediately that $\norm{K}_{L^\infty}\lleq h^{-n+1}$.

\subsection{Transverse initial directions}

For the next part of the analysis, it is useful to apply the Airy-Poisson formula introduced in \cite{ILP21}. Recalling the observations made in \ref{Airysection}, due to the radial symmetry of the kernel in the directions tangent to the boundary, we can reduce to the two-dimensional case. Indeed, after applying the Airy-Poisson formula, we can write the kernel as \begin{align}\label{poissker2}
    &K((a,0),(x,y))=\\
    &=\frac 1 {(2\pi h)^{n+1}}\sum_{N\in \ZZ} \int e^{\frac i h \tilde\Phi_{N,a, x, y, h} (\alpha,t, |\eta|,\theta,  \sigma , s)  } \Psi_1 (t, |\eta|, \alpha, s, \sigma) ds d\sigma dt d\alpha |\eta|^{n-1}d|\eta|d\theta.\notag
\end{align}

Here \begin{align*}
    \tilde \Phi_{N,a, x, y, h}& (\alpha,t, |\eta|,\theta,  \sigma , s) =(|\eta| \theta) \cdot  y  -  t
    \\  +&|\eta|\qty(\frac{\sigma^3 + s^3}{3} +\sigma (x-\alpha) +s(a-\alpha) -N h/|\eta| L((|\eta|/h)^{2/3}\alpha) + t\sqrt{1+\alpha})  ,
\end{align*}
thus, after isolating the integration with respect to $\theta$, notice as in \ref{spherical_stuff} \[
\int_{\SS^{n-2}} e^{i\frac{|\eta|}{h} y \cdot \theta} d\theta=\qty(\frac h{| \eta ||y||})^{{\frac{n-2} 2}} \qty(e^{i\frac{| \eta| | y|} h } \Theta_+\qty(\frac h{ |\eta || y|})+e^{-i\frac{| \eta| | y|} h}  \Theta_-\qty(\frac h{ |\eta || y|})),
\]

where $\Theta_\pm$ are classical symbols of order 0, therefore, we can reduce to the two dimensional case.

For the rest of this section, we are going to focus on $n=2$, and with a slight abuse of notation, we are going to denote with $K$ the kernel in two dimensions. Fix $a, x, y$ and $h$. Then we can write this kernel as
\[
K ((a,0), (x,y))=\sum_{N\in \ZZ} v_N
\]
where
\[
v_N=\frac 1 {(2\pi h)^3}\int_{\RR^5}e^{i\frac 1 h \left(\Phi_{N,a, x, y, h} (\alpha,t, \eta, \sigma , s)  \right)} \Psi_1(\eta, t, \alpha) ds d\sigma dt d\alpha d\eta. 
\]
with \begin{align}\label{phaseN}
    \frac 1 \eta \Phi&_{N}( \eta, t,\alpha,  \sigma , s)=\\&= y + \sigma^3/3 +\sigma (x-\alpha) + s^3/3 +s(a-\alpha) -N h/\eta L((\eta/h)^{2/3}\alpha) + t\sqrt{1+\alpha} - \frac t \eta \notag
\end{align}
 and $\Psi_1$ was defined in \ref{oneofthecutoffs}.

Moreover, since we are analyzing the sum for $k\geq \Lambda=(h/y^3)^{1/2}$, the Airy-Poisson formula implies that we only have to consider the values of $\omega$ that are bigger than $\omega_{\Lambda'}\ggeq h^{1/3}/y$ with $\Lambda'=\lfloor \Lambda\rfloor$. Hence, remembering that $\alpha$ was defined in \ref{poissker} though the change of variables $\omega=(\eta/h)^{2/3} \alpha$, then we can reduce the range of $\alpha$ to the interval $ h/y\lleq \alpha \lleq 1$.

\begin{lemma}\label{nbounds1}
     There exists a constant $C_1$ such that $\sum_{|N|\geq C_1}|v_N|=O(h^{\infty})$.
\end{lemma}
\begin{proof}
    Analyzing the phase described in equation \ref{phaseN}, notice that this is singular with respect to the variable $s$ if and only if $s^2 =\alpha-a$. In particular, if $|s| \ggeq |N|^\eps \alpha^{1/2}$, then the derivative of the phase with respect to $s$ satisfies $|\partial_s \Phi_N|\ggeq s^2\ggeq \alpha N^{2 \eps}$, and integrating by parts $M$ times, we can bound the integral as $|v_N|\lleq h^{M-3} \alpha^{-M} |N|^{-M\eps}\lleq h^{-3} y^M |N|^{-M\eps }$, the contribution is summable, and bounded by $O(h^{\infty})$. Hence, we can reduce the analysis to the region where $|s|\lleq \alpha^{1/2}N^{\eps}$, and similarly $|\sigma |\lleq \alpha^{1/2}N^{\eps}$. Moreover, if $\alpha \leq a,$ then the phase cannot be stationary in $s$, thus we can restrict ourselves to the case where $\alpha\geq a.$

    Considering now the derivative with respect to $\alpha$, \[
    \partial_\alpha \Phi_N=\eta \qty[-\sigma - s +\frac{t}{2\sqrt{1+\alpha}} - 2 N \alpha^{1/2} \qty(1-\frac 3 4 B'\qty(\frac{\alpha^{3/2} \eta} h ))]
    \]
    and\[
    \partial_\eta \Phi_N= y + \frac{\sigma^{3}}{3} +\sigma(x-\alpha) + \frac{s^{3}}{3} +s(a-\alpha) +t\sqrt{\alpha +1} - \frac 4 3 N\alpha^{3/2}\qty(1-\frac 3 4 B'\qty(\frac{\alpha^{3/2} \eta} h ))
    \]

    Notice that in the support of the amplitude, $\alpha \ggeq h/y $, thus $\frac{\alpha^{3/2} \eta} h \ggeq \frac{h^{1/2}}{ y^{3/2}}\ggeq 1$, but we can estimate $B'\qty(\frac{\alpha^{3/2} \eta} h )=O(h^{2} \alpha^{-3}).$ Therefore, \begin{align*}
        |\partial_\eta \Phi_N|&\ggeq |N| \alpha^{3/2} -  |y+t\sqrt{\alpha +1}|-\qty|\frac{\sigma^{3}}{3} +\sigma(x-\alpha) + \frac{s^{3}}{3} +s(a-\alpha)|\\
        &\ggeq (|N|-3|N|^\eps)\alpha^{3/2} - |y+t\sqrt{\alpha +1}|,
    \end{align*}

    and, in a similar way,
    \begin{align*}
        |\partial_\alpha \Phi_N|&\ggeq |N| \alpha^{1/2} -  \qty|\frac{t}{2\sqrt{\alpha +1}}|-|\sigma+s|\ggeq (|N|-2|N|^\eps)\alpha^{1/2}-\qty|\frac{t}{2\sqrt{\alpha +1}}|.
    \end{align*}

    We can split the integral in two parts, by inserting a smooth partition $\psi_5\qty(\frac{|t|}{|N|\sqrt{\alpha(\alpha+1)}})$ where $\psi_5$ is supported in $(-3, 3)$ and $1-\psi_5$  is supported in $\RR\setminus (-2, 2)$. Consider then the region where $|t| \leq 3|N|\sqrt{\alpha(\alpha+1)}$. In this case, $|\partial_\alpha \Phi_N| \ggeq |N| \sqrt \alpha$, and integrating by parts $M$ times in $\alpha$ gives a gain of $O\qty(\qty(\frac{h}{N\alpha^{3/2}})^M).$

    On the other hand, in the support of $
    1-\psi_5 \qty(\frac{|t|}{|N|\sqrt{\alpha(\alpha+1)}})$, we have that for sufficiently large $N$, \[
    |\partial_\eta \Phi_N|\geq |t|\sqrt{\alpha+1} -|y|-\frac 3 2 |N| \alpha^{3/2}\geq \frac 1 4 |t| - |y|\ggeq |N|\sqrt\alpha,
    \]
    where the last inequality is justified because $y/|t|\lleq y |N|^{-1} \alpha^{-1/2} \lleq y^{3/2} h^{-1/2} |N|^{-1}\leq 1/C_1$ if $|N|\geq C_1$. Thus by taking this constant large enough, we can deduce that $|\partial_\eta \Phi_N|\ggeq |t|\ggeq |N| \alpha^{1/2}$. Again, integrating by parts $M$ times, we get a gain of $O\qty(\qty(\frac h {N \alpha^{1/2}})^M)$

    Then, the final integral is bounded by \[
    |v_N|\lleq_M N^{-M}h^{M-3}\int_{h/y}^2 \alpha^{-3M/2} d\alpha\lleq N^{-M} h^{-3} (y^3/h)^{M/2}
    \]

    Therefore, the contributions are summable, and using that $y\lleq h^{1/2}$, we can get the conclusion. 
\end{proof}

\begin{remark}\label{noBanymore}
    If $N \lleq \frac {\alpha^{3/2}} h$, notice that $$N h/\eta L((\eta/h)^{2/3}\alpha)=\frac 4 3 N \alpha^{3/2} -N\frac h \eta \sum_{j=1}^{\infty}b_j\left(\frac{h}{\eta \alpha^{3/2}}\right)^{j}= \frac 4 3 N \alpha^{3/2} + N\frac h \eta O(1),$$ therefore we can absorb the summation inside the amplitude, and it is enough to consider the equivalent form of the phase \[
\eta\left(y + \sigma^3/3 +\sigma (x-\alpha) + s^3/3 +s(a-\alpha) - \frac 4 3 N \alpha^{3/2} + t\sqrt{1+\alpha}\right) - t.
\]

In particular, in our case, this is always verified, because $\frac {\alpha^{3/2}} h\ggeq h^{1/2}/y^{3/2}\ggeq 1.$
\end{remark}

\begin{lemma}
    When $N=0$ we have that \[
    |v_0|\lleq \frac 1 {h^{1/2}|y|^{1/2}}
    \]
\end{lemma}

\begin{proof}
    Notice first that we can eliminate the cutoff $1-\upsilon$. Indeed, let \[
    \widetilde {v}_0 := h^{-3}\int e^{\frac{i} h \phi_0} \eta^2\psi_1(\eta)\psi_2(\eta\sqrt{1+\alpha})\widetilde\rho(t) ds d\sigma d\alpha dt d\eta.
    \]
    Then we can bound the difference between $\widetilde v_0$ and $v$, by noticing that this is an integral supported in $\alpha\in (-\infty, Ch/(|y|\eta^{2/3}))$ for every fixed $\eta$ for some constant $C$. Then, recall the exponential decay of the Airy function for positive arguments:\[
    \left|\int_\RR e^{\frac{i\eta}  h \qty(s^3 - (\alpha-a) s )} ds\right| \lleq \frac{h^{1/2} }{h^{1/6} + |\alpha-a|^{1/4} } e^{-\frac c h (a-\alpha)_+^{3/2}}
    \]
    and similarly for the integral in $d\sigma$. Make the change of variables $\tau= \eta\sqrt{\alpha+1}$, $d\eta=(1+\alpha)^{-1/2} d\tau$. Then, by integrating in $dt$ we obtain $\widehat{\widetilde\rho}((1-\tau)/h)$.  In particular,
    \[
    \int_{\mathbb R}\left|\widehat{\widetilde\rho} \left(\frac{1-\tau}{h}\right)\right| d\tau=h\norm{\widehat{\widetilde\rho}}_{L^1(\mathbb R)}.\]
    Then we can integrate in $d\tau$ and apply Cauchy-Schwarz:
    \[\left|\widetilde v_0-v\right|\lleq\frac{1}{h}\qty(\int_{-\infty}^{Ch/|y|}\frac{e^{-2c(x-\alpha)_+^{3/2}/h}}{\left(h^{1/6}+|\alpha-x|^{1/4}\right)^2} d\alpha)^{1/2}\qty(\int_{-\infty}^{Ch/|y|}\frac{e^{-2c(a-\alpha)_+^{3/2}/h}}{\left(h^{1/6}+|\alpha-a|^{1/4}\right)^2} d\alpha)^{1/2}.
    \]
    But  \[
    \int_{-\infty}^{Ch/|y|}\frac{e^{-2c(x-\alpha)_+^{3/2}/h}}{\left(h^{1/6}+|\alpha-x|^{1/4}\right)^2} d\alpha\lleq h^{1/3}+\left(\frac{Ch}{|y|}-x\right)_+^{1/2}\lleq  \qty(\frac{h}{|y|})^{1/2}
    \]
    and similarly for $a$. Thus we can conclude that \[
    \left|\widetilde v_0-v\right|\lleq \frac 1 {\sqrt{h |y|}}.
    \] 
    
    Then it's enough to prove the same bound for $\widetilde v_0$.

    Consider the integrals in $s$ and $\sigma.$ Notice that we can insert harmless smooth cutoffs  $\psi_7(s/\sqrt{\alpha+1})$ and $\psi_7(\sigma/\sqrt{\alpha+1}))$ supported in $(-3/4, 3/4)$ and equal to 1 in $(-2/3,2/3)$, up to an error of $O(h^M)$ for every $M$, since we can integrate by parts in the variable outside the interval and the the norm of the derivative of the phase is bounded from below by a constant. Indeed, in the support of $1-\psi_7$, we have that $|\partial_s \phi_0|=s^2 -\alpha+a\geq \frac 4 9 (\alpha+1) - \alpha+a>\frac 4 9  - \frac 5 9 \alpha$. But in the support of $\psi_1(\eta)$ and $\psi_2(\eta\sqrt{\alpha+1})$ we have respcetively that $\eta\geq \frac 4 5 $ and $\eta\sqrt{\alpha+1}\leq \frac {21}{20}$, thus $\alpha\leq 185/256$, thus $\frac 4 9  - \frac 5 9 \alpha\geq 11/256,$ and this implies that we can integrate by parts in $s$. The same reasoning applies to $\sigma.$

    Then set $\xi=\sigma+s$ and $\zeta=\eta(\sigma-s)/2$, and the phase becomes
    \[
    \widetilde {\phi}_0=\frac{\tau}{\sqrt{1+\alpha}}\qty[y+\xi\qty(1+\frac{x+a}{2}+\frac{\xi^2}{12})]-\frac{\tau^2-\zeta^2}{\tau} \xi\sqrt{1+\alpha}+(x-a)\zeta.
    \]

    For every $\tau$, consider the integral \[
    I(\tau):=\int e^{i\widetilde{\phi}_0/h} \Psi_4(\alpha, \xi, \zeta, \tau) d \alpha d \xi d\zeta, 
    \]

    where \[\Psi_4(\alpha, \xi, \zeta, \tau)=\frac{\tau}{1+\alpha}\psi_1\left(\frac{\tau}{\sqrt{1+\alpha}}\right)\psi_2(\tau)\psi_7\left(\frac{\xi}{2\sqrt{\alpha+1}}+\frac{\zeta}{\tau}\right)\psi_7\left(\frac{\xi}{2\sqrt{\alpha+1}}-\frac{\zeta}{\tau}\right).\]
    In particular, in the support of the amplitude, $\tau\approx 1$ and $\frac{|\zeta|}\tau\leq\frac 3 4 $. 
    For fixed $\zeta,\tau$, the derivatives of the phase in $\alpha$ and $\xi$ are
    \begin{align*}
    \partial_\alpha\widetilde{\phi}_0&=-\frac{\tau}{2(1+\alpha)^{3/2}}\left[y+\xi\left(1+\frac{x+a}{2}+\frac{\xi^2}{12}\right)\right]-\frac{(\tau^2-\zeta^2)\xi}{2\tau\sqrt{1+\alpha}},\\
    \partial_\xi\widetilde{\phi}_0&=\frac{\tau}{\sqrt{1+\alpha}}\left(1+\frac{x+a}{2}+\frac{\xi^2}{4}\right)-\frac{\tau^2-\zeta^2}{\tau}\sqrt{1+\alpha}.
    \end{align*}
    At a critical point $(\alpha_c,\xi_c)$, the equation $\partial_\xi\widetilde{\phi}_0=0$ is
    \[(1+\alpha_c)\left(1-\frac{\zeta^2}{\tau^2}\right)=1+\frac{x+a}{2}+\frac{\xi_c^2}{4}.\]
    Substituting this identity into $\partial_\alpha\widetilde{\phi}_0=0$ implies
    \[
    y+(2+x+a)\xi_c+\frac{\xi_c^3}{3}=0.
    \]
    In particular, this equation admits only one solution $\xi_c$ and this satisfies $0<-\xi_c \approx y$ and $\xi_c$ is independent of $\zeta$. 

    Differentiating once more we obtain
    \begin{align*}
    \partial_{\alpha,\alpha}^2\widetilde{\phi}_0&=\frac{3\tau}{4(1+\alpha)^{5/2}}\left[y+\xi\left(1+\frac{x+a}{2}+\frac{\xi^2}{12}\right)\right]+\frac{(\tau^2-\zeta^2)\xi}{4\tau(1+\alpha)^{3/2}},\\
    \partial^2_{\alpha,\xi}\widetilde{\phi}_0&=-\frac{\tau}{2(1+\alpha)^{3/2}}\left(1+\frac{x+a}{2}+\frac{\xi^2}{4}\right)-\frac{\tau^2-\zeta^2}{2\tau\sqrt{1+\alpha}},\\
    \partial_{\xi,\xi}^2\widetilde{\phi}_0&=\frac{\tau\xi}{2\sqrt{1+\alpha}}.
    \end{align*}
    Thus, the hessian computed in the critical points is ,
    \[
\Hess_{(\alpha,\xi)}\widetilde{\phi}_0(\alpha_c,\xi_c)=\frac{1}{2\tau\sqrt{1+\alpha_c}}\begin{pmatrix}
-\dfrac{(\tau^2-\zeta^2)\xi_c}{1+\alpha_c} & -2(\tau^2-\zeta^2)\\
-2(\tau^2-\zeta^2) & \tau^2\xi_c
\end{pmatrix}.
\]
And the determinant is
\begin{align*}
\det \Hess_{(\alpha,\xi)}\widetilde{\phi}_0(\alpha_c,\xi_c)&=-\frac{\tau^2-\zeta^2}{(1+\alpha_c)^2}\left[\frac{\xi_c^2}{4}+(1+\alpha_c)\left(1-\frac{\zeta^2}{\tau^2}\right)\right]\\
&=-\frac{(\tau^2-\zeta^2)(2+x+a+\xi_c^2)}{2(1+\alpha_c)^2}.
\end{align*}
On the support of the amplitude, $\tau\approx1$, $|\zeta|\leq\tau/2$, and $1+\alpha_c\approx1$, so this determinant is uniformly bounded away from zero.

The phase computed in the critical points becomes
\[
\widetilde {\Phi}_0(\zeta, \tau):= \widetilde {\phi}_0(\alpha_c, \xi_c, \zeta, \tau)=(x-a)\zeta-2\xi_c\sqrt{1+\frac{x+a}{2}+\frac{\xi_c^2}{4}} \sqrt{\tau^2-\zeta^2}.\]
Stationary phase in $(\alpha,\xi)$ (see for example \cite{zworski}) implies that
\[
\int e^{\frac i h\widetilde {\phi}_0(\alpha,\xi,\zeta,\tau)}\Psi_4(\alpha,\xi,\zeta,\tau) d\alpha d\xi=h e^{i\widetilde {\Phi}_0/h}\Psi_5(\zeta,\tau,x,a,y)+O(h^2).\]
Differentiating $\widetilde {\Phi}_0$ in $\zeta$ we obtain
\[
\partial_\zeta^2\widetilde {\Phi}_0=\frac{2\xi_c\tau^2}{(\tau^2-\zeta^2)^{3/2}}\sqrt{1+\frac{x+a}{2}+\frac{\xi_c^2}{4}},\implies  |\partial_\zeta^2\widetilde {\Phi}_0|\approx |\xi_c| \approx y.
\]
Then, a standard application of van der Corput for every fixed $\tau$ implies
\[
\qty|\int e^{i\widetilde {\Phi}_0/h}\Psi_5(\zeta,\tau,x,a,y) d\zeta|\lleq\left(\frac{h}{y}\right)^{1/2}.
\]
Thus we can integrate in $\tau$ and obtain that \[
    |v_0|\lleq \frac 1 {h^3}\qty|\int I(\tau)\widehat{\widetilde\rho} \left(\frac{1-\tau}{h}\right) d\tau |\lleq \frac{1}{\sqrt{hy}}.
    \]
\end{proof}

\begin{lemma}
    When $1\leq |N|\leq C_1 $, the integral is bounded by: \[
    |v_N|\lleq \frac 1 {h^{1/2}|y|^{1/2}}.
    \]
\end{lemma}

\begin{proof}

Following the previous remark, we write $v_N$ as \[
v_N = \frac 1 {h^{3}} \int e^{\frac i h  \phi_N } \Psi_3(\alpha, t, \eta) d \alpha d \eta d t d \sigma d s +O(h^{\infty})
\] where 

\[
\phi_N(\eta, t ,\alpha, \sigma, s)= \eta\left( y+\frac{\sigma^{3}}{3}-(\alpha-x)\sigma+\frac{s^{3}}{3}-(\alpha-a)s+\sqrt{\alpha+1}t- \frac 4 3 N \alpha^{3/2}\right) - t,
\]
and \[\Psi_3(\alpha, t, \eta)=\qty(1-\upsilon\qty(\eta^{2/3} \alpha y h^{-1}))e^{iN B(\eta\alpha^{3/2}/h)}\Psi_2(\alpha, t, \eta),\]
with $\Psi_2(\alpha, t, \eta)= \eta^2\psi_1(\eta)\psi_2\qty(\eta\sqrt{1+\alpha})\tilde \rho(t).$ In particular, $|\partial^{j}_\alpha \partial^{k}_t\partial^{\ell}_\eta\Psi_2|\lleq 1.$ Moreover, in the neighbourhood where $\upsilon(\eta^{2/3} \alpha y h^{-1})$ is not identically 0 or 1, we have that the argument $\eta^{2/3} \alpha y h^{-1}\approx 1$, thus \[
\qty|\partial^{j}_\alpha \partial_\eta^{\ell}\upsilon(\eta^{2/3} \alpha y h^{-1})|\lleq \alpha^{-j}.
\]
Finally, $\partial^m B(u)\lleq u^{-1-m},$ thus $\partial^{j}_\alpha \partial_\eta^{\ell}B(\eta \alpha^{3/2}h^{-1})\lleq \alpha^{-j}$, because in the support $\alpha\ggeq h/y\ggeq h^{1/2}.$

Notice that if $|s^2 - \alpha+a|\geq \eps_0\alpha$, for some small constant $\eps_0$, then $|\partial_s \phi_N|= \eta(s^2 - (\alpha-a))\ggeq \alpha$. Thus consider $\psi_6 \in C^\infty_c$ is supported in $(-\eps_0, \eps_0)$ and is equal to 1 in $(-\eps_0/2, \eps_0/2)$. If we insert the cutoff $1-\psi_6\qty(\frac{s^2-\alpha+a}{\alpha})$ in the integral, we obtain, integrating by parts $M$ times in $s$: \[
\qty|\int e^{i \phi_N/h}\Psi_3(\alpha, t, \eta)\qty(1-\psi_6\qty(\frac{s^2-\alpha+a}{\alpha})) ds|\lleq \alpha \qty(\frac h{\alpha^{3/2}})^M\lleq\qty(\frac {y^{3/2}}{h^{1/2}})^M \lleq {h^{M/4}}.
\]
Because $\qty|\partial_s\psi_6\qty(\frac{s^2-\alpha+a}{\alpha})|\lleq s/\alpha\lleq  \alpha^{-1/2}$, where the last inequality is justified because in the support of $\psi'$ we have that $s^2\lleq \alpha$. This implies that the contribution given by $1-\psi_6$ is $O(h^\infty).$ The same result can be obtained for $\sigma$, thus we can add the cutoffs $\psi_6\qty(\frac{s^2-\alpha+a}{\alpha})\psi_6\qty(\frac{\sigma^2-\alpha+x}{\alpha})$. In particular, in the support of this cutoff $|s|, |\sigma|\leq \frac 6 5 \sqrt \alpha.$

It is useful to make the change of variables $\tau= \eta \sqrt{\alpha+1}$. Since $d\eta= \frac 1 {\sqrt{\alpha+1}} d\tau,$ in the support of the amplitudes the Jacobian factor is $({\alpha+1})^{-1/2}\approx 1$. Thus, to summarise, we are now considering the integral \[
\widetilde v_N:= \frac 1 {h^{3}}\int e^{i \widetilde \phi_N/h}\Psi_4(\alpha, t, \tau, s, \sigma) d\alpha d t d \tau d\sigma d s = v_N+O(h^\infty)
\]
where \[
\widetilde{\phi}_N=\frac{\tau}{\sqrt{1+\alpha}}\qty(y+\frac{\sigma^3} 3-(\alpha-x)\sigma + \frac{s^3} 3 -(\alpha-a)s-\frac43N\alpha^{3/2})+ (\tau-1)t.
\]

and \[\Psi_4(\alpha, t, \tau, s, \sigma)= \Psi_3(\alpha, t, \tau(1+\alpha)^{-1/2}) \psi_6\qty(\frac{s^2-\alpha+a}{\alpha})\psi_6\qty(\frac{\sigma^2-\alpha+x}{\alpha})(1+\alpha)^{-1/2}.\]

And \[
|\partial^{j}_\alpha \partial^{k}_t\partial^{\ell}_\tau\partial^{p}_s\partial^{q}_\sigma\Psi_4|\lleq \alpha^{-j-(p+q)/2}.
\]

Consider first $|N|\geq 2$. Notice that the derivative with respect to $\alpha$ of the new phase $\tilde \phi_N$ for any fixed choice of $\tau, t, \sigma, s$ is 
\[\partial_\alpha\widetilde{\phi}_N=-\frac{\tau}{2(1+\alpha)^{3/2}}\qty(y+\sigma\left(2+\alpha+x+\frac{\sigma^2}{3}\right)+s\left(2+\alpha+a+\frac{s^2}{3}\right)+\frac{4N}{3}(2\alpha+3)\sqrt{\alpha}).\]

But $2+\alpha+a+\frac{s^2}{3}\leq 2\alpha+3$, because $|s|\leq \frac 6 5 \sqrt{\alpha}$, and similarly for $\sigma$, therefore, \[\frac{2(1+\alpha)^{3/2}}{\tau}|\partial_\alpha\widetilde{\phi}_N|\geq\left(\frac{4|N|}{3}-\frac52\right)(2\alpha+3)\sqrt{\alpha}-|y|\ggeq \sqrt{\alpha},\]

because $|N|\geq 2$, and $\alpha\ggeq h/|y|.$ Similarly, one can verify that $|\partial^{j}_\alpha \widetilde{\phi}_N|\lleq \alpha^{3/2-j}$, thus integrating by parts $M$ times implies that \[
|\widetilde{v}_N|\lleq \frac 1 {h^3} \qty(\frac{h}{\alpha^{3/2}})^M
\]
and we can conclude that $|\widetilde{v}_N|=O(h^\infty)$ for any $2\leq|N|\leq C_1$. 

Consider now $N=1$. The same argument applies to $N=-1$, after switching the sign of $y, \sigma$ and $s$. In particular, we can use the previous estimate for the derivative of the phase with respect to $\alpha$ to conclude that if either $s$ or $\sigma$ is positive, then 
 \[
 \frac{2(1+\alpha)^{3/2}}{\tau}|\partial_\alpha\widetilde{\phi}_N|\geq\left(\frac{4}{3}-\frac 6 5 \right)(2\alpha+3)\sqrt{\alpha}-|y|\ggeq \sqrt{\alpha},
 \]
 and integrating by parts $M$ times leads to exactly the same result as before. Thus it is useful to make the change of variables $\Sigma:=\sigma/\sqrt{\alpha}$ and $S:=s/\sqrt{\alpha}$. These two new variables satisfy $|\Sigma|, |S|\leq 6/5$, $|S^2 - 1+a/\alpha|<\eps_0$ and $|\Sigma^2 - 1+x/\alpha|\leq \eps_0$.

 Using again the same estimate on the derivative with respect to $\alpha$, we notice that if $\alpha<5a$, then, using the previous bound on $S$, we have that $|S|\leq \sqrt{\eps_0 +\frac 4 5 }$. On the other hand, $|\Sigma|\leq \sqrt{1+\eps_0}$. Thus, since $0<a,x\leq 1/20$, by choosing $\eps_0$ small enough, we can use the fact that $\alpha S^2\leq \alpha - a + \eps_0$ to conclude that \[
 2+\alpha +a+\alpha S^2/3\leq  2+\frac 4 3 \alpha+\frac 2 3 a + \frac {\eps_0} 3\alpha\leq \qty(\frac 2 3 + \frac 1 {90})(2\alpha+3),\]
 and similarly for $x$ and $\Sigma$, then 
 \begin{align*}
     \frac{2(\alpha+1)^{3/2}}{\tau}|\partial_\alpha \widetilde\phi_1|& \geq \qty(\frac 4 3-\frac{61}{90}\qty(\sqrt{\frac 4 5  + \eps_0} + \sqrt{1+\eps_0}))(2\alpha + 3)\sqrt{\alpha}-|y|\ggeq \sqrt{\alpha}
 \end{align*}
 if $\eps_0$ is small enough (e.g. $\eps_0\leq 1/100$). 
 
 Thus, up to an error of $O(h^\infty)$, we introduce another cutoff $\psi_8(a/\alpha)$ with $\psi_8$ supported in $(-1/4, 1/4)$ and equal to 1 in $(-1/5, 1/5).$

Then, for a fixed $\alpha, \tau$, we consider the integral
\[
J(\alpha, \tau):= \iint e^{i \lambda\overline{\Phi}_1(S, \Sigma) } \Psi_5(S, \Sigma) dS d\Sigma
\]
where $\overline{\Phi}_1(S, \Sigma):= \frac {S^3} 3 - S(1-a/\alpha) + \frac {\Sigma^3} 3 - \Sigma(1-x/\alpha)$, and $ \lambda=\frac{\tau\alpha^{3/2}}{h\sqrt{1+\alpha}}\ggeq h^{-1/4}$ is a large parameter, and the amplitude is $\Psi_5(S,\Sigma):=\psi_6(S^2 - 1+a/\alpha)\psi_6(\Sigma^2 - 1+x/\alpha).$ In particular, $\Psi_5$ isolates the four critical points of $\overline{\Phi}$: $(\Sigma_c, S_c)=\qty(\pm\sqrt{1-\frac x \alpha}, \pm\sqrt{1-\frac a \alpha})$. We already know that if either is positive, then we can integrate by parts obtaining $O(h^\infty)$, so the only remaining critical point is $(\Sigma_c, S_c)= \qty(-\sqrt{1-\frac x \alpha}, -\sqrt{1-\frac a \alpha})$.

The determinant of the Hessian computed in the critical point is $4\sqrt{1-x/\alpha}\sqrt{1-a/\alpha}\approx 1$. Then a standard version of the stationary phase lemma (see e.g. \cite[Theorem 3.16]{zworski}) allows us to conclude that
\[J(\alpha, \tau)= \pi e^{-i\pi/2}\frac{e^{i\lambda\overline{\Phi}(S_c,\Sigma_c)}}{\lambda((1-x/\alpha)(1-a/\alpha))^{1/4}}+O(\lambda^{-2}).\]

Thus, we can write
\[
\widetilde v_{1}= \frac 1 {h^3} \int e^{\frac i h \frac \tau{\sqrt{\alpha+1}}\qty(y -\frac 4 3 \alpha^{3/2})}\psi_2(\tau)\widehat{\widetilde\rho}\left(\frac{1-\tau}{h}\right)\Psi_6(\alpha, \tau) J(\alpha, \tau) \alpha d\alpha d\tau+O(h^\infty).
\]

where
\begin{align*}
\Psi_6(\alpha,\tau)&:=\frac{\tau^2}{({1+\alpha})^{3/2}}\psi_1\qty(\tau/\sqrt{\alpha+1})\psi_8(a/\alpha)\qty(1-\upsilon(\tau^{2/3}\alpha |y|/(h(\alpha+1)^{1/3})))e^{iB(\lambda)},\\
\Psi_7(\alpha,\tau)&:=\frac{\pi e^{-i\pi/2}\sqrt{\alpha+1}}{\tau[(\alpha-x)(\alpha-a)]^{1/4}}\,\Psi_6(\alpha,\tau).
\end{align*}

Since $\int_{\RR}|\widehat{\widetilde\rho}((1-\tau)/h)|d\tau=h\norm{\widehat{\widetilde\rho}}_{L^1}$, then we can integrate the error term $O(\lambda^{-2})$ of $J$, thus obtaining a countribution bounded by
\[\frac{C}{h^3} h\int_{ch/|y|}^{\infty}h^2\alpha^{-2} d\alpha\lleq\frac{|y|}{h}.
\]

Thus, isolating the integral in $\alpha$, we can rewrite ${v}_1$ as
\[
v_1=\frac 1 {h^2}\int\qty(\int e^{i\tau\widetilde\Phi_{1}(\alpha)/h}\Psi_{7}(\alpha,\tau) d\alpha)\psi_2(\tau)\widehat{\widetilde\rho}\qty(\frac{1-\tau}{h})d\tau+O(|y|/h),\]
where
\[\widetilde\Phi_1(\alpha)=\frac{1}{\sqrt{1+\alpha}}\qty(y+\frac{2}{3}(\alpha-x)^{3/2}+\frac{2}{3}(\alpha-a)^{3/2}-\frac 4 3 \alpha^{3/2}).\]

Let\[
I(\tau):=\qty(\int e^{i\tau\widetilde\Phi_{1}(\alpha)/h}\Psi_{7}(\alpha,\tau) d\alpha).
\]
If we are able to prove that, uniformly for $\tau$ in the support of $\psi_2$ that \begin{equation}\label{I(tau)bound}
    |I(\tau)|\lleq \sqrt{ \frac{h} {|y|}}
\end{equation}
then, integrating in $\tau$, and using once again that $\int_\RR |\widehat {\widetilde\rho}((1-\tau)/h)|d\tau\lleq h$, we can derive the conclusion $|v_1| \lleq (h|y|)^{-1/2}$.

Since the amplitude is supported where $\alpha\geq 4a$, then we can conclude that the denominator $(\alpha - a)^{1/4}(\alpha-x)^{1/4}$ are never singular in the support, and that the amplitude has norm bounded by $|\Psi_7|\lleq \alpha^{-1/2}$

Differentiating in $\alpha$ gives
\begin{equation}\label{alpha_cr}
\widetilde\Phi_1'(\alpha)=-\frac{y+\frac{4}{3}(2\alpha+3)\sqrt{\alpha}-\frac 2 3 (2\alpha+a+3)\sqrt{\alpha-a}-\frac 2 3 (2\alpha+x+3)\sqrt{\alpha-x}}{2(1+\alpha)^{3/2}}
\end{equation}

If $y>0$, notice that $\alpha\mapsto \widetilde\Phi_1'(\alpha)$ is increasing and bounded above by $-cy$. Since $\alpha\geq ch/|y|$, the supremum and total variation of $\Psi_{7}$ are $O(\sqrt{y/h})$. Thus we can apply the first derivative estimate to obtain 
\[
\left|\int e^{i\tau\widetilde\Phi_1(\alpha)/h}\Psi_{7}(\alpha,\tau) d\alpha\right|\lleq\sqrt{\frac{h}{y}}.
\]

If $y<0$, then consider the second derivative of the phase with respect to $\alpha$:
\[
\widetilde\Phi_1''(\alpha)=\frac 1 {(1+\alpha)^{5/2}}\qty(\frac 3 4 y+\frac{(1+x)^2}{2\sqrt{\alpha-x}}+\frac{(1+a)^2}{2\sqrt{\alpha-a}}-\frac{1}{\sqrt{\alpha}}).
\]

Since $y<0$, then we have that, the equation \ref{alpha_cr}, then $|y|\approx \frac{a+x}{\sqrt{\alpha_c}}$ where $\alpha_c$ is the value of $\alpha$ such that $\widetilde{\Phi}'_1(\alpha_c)=0$. Indeed, rationalizing the equation \ref{alpha_cr}: 
\begin{align*}
-2(1+\alpha)^{3/2}\widetilde\Phi_1'(\alpha)-y&=\frac 2 3 \frac{x(3+x+\alpha-\sqrt{\alpha(\alpha-x)})}{\sqrt{\alpha}+\sqrt{\alpha-x}}+\frac 2 3 \frac{a(3+a+\alpha-\sqrt{\alpha(\alpha-a)})}{\sqrt{\alpha}+\sqrt{\alpha-a}}\\
&\approx \frac{a+x}{\sqrt{\alpha}}.
\end{align*}
where the last equation is justified because, since $0<x<a<\alpha/4$,\[
\sqrt{\alpha-a}\approx\sqrt{\alpha},\qand \frac  a 2\leq\alpha-\sqrt{\alpha(\alpha-a)}=\frac{a\sqrt{\alpha}}{\sqrt{\alpha}+\sqrt{\alpha-a}}\leq a.
\]
and similarly for $a$ replaced by $x$.

Thus, we can combine the two values of the derivatives in order to cancel the contributions given by $y$: \begin{align*}
    {(1+\alpha)^{5/2}}\widetilde{\Phi}''_1(\alpha)-\frac 3 4 y&= \frac 1 2 \qty(\frac{\sqrt{\alpha}-\sqrt{\alpha-x}}{\sqrt{\alpha}\sqrt{\alpha-x}} +\frac{\sqrt{\alpha}-\sqrt{\alpha-a}}{\sqrt{\alpha}\sqrt{\alpha-a}})+\frac{2x+x^2}{2\sqrt{\alpha-x}}+\frac{2a+a^2}{2\sqrt{\alpha-a}}.
\end{align*}

Hence,
\begin{align*}
2(1&+\alpha)^{3/2}\widetilde\Phi_1''(\alpha)+3\sqrt{1+\alpha}\,\widetilde\Phi_1'(\alpha)=\\
=&\frac{2\alpha-a+1}{\sqrt{\alpha-a}}-\frac{2\alpha+1}{\sqrt{\alpha}}+\frac{2\alpha-x+1}{\sqrt{\alpha-x}}-\frac{2\alpha+1}{\sqrt{\alpha}}\\
=&\sqrt{\alpha-a} - \sqrt{\alpha}+(\alpha+1)\qty(\frac{\sqrt{\alpha}-\sqrt{\alpha-a}}{\sqrt{\alpha}\sqrt{\alpha-a}})\\
&+\sqrt{\alpha-x} - \sqrt{\alpha}+ (\alpha+1)\qty(\frac{\sqrt{\alpha}-\sqrt{\alpha-x}}{\sqrt{\alpha}\sqrt{\alpha-x}})\\
=&\frac{a}{\sqrt{\alpha-a} + \sqrt{\alpha}}\qty(\frac{\alpha+1}{\sqrt{\alpha(\alpha-a)}}-1)+\frac{x}{\sqrt{\alpha-x} + \sqrt{\alpha}}\qty(\frac{\alpha+1}{\sqrt{\alpha(\alpha-x)}}-1)\\
\approx&\frac{a+x}{\alpha^{3/2}}
\end{align*}

This shows that in the critical point, \[
\widetilde\Phi_1''(\alpha_c) \approx\frac{a+x}{\alpha_c^{3/2}} \approx\frac{|y|}{\alpha_c}.
\]

The same bound can be extended with the same argument to the whole interval $I\subset (4a, C)$ where for every $\alpha \in I$ we have that $|2(\alpha +1)^{3/2}\widetilde\Phi'_1(\alpha)|\leq |y|/4$. In particular, in this interval we have that $\alpha \approx (a+x)^2/|y|^2$, thus we have that $|I|\lleq (a+x)^2/|y|^2$. Therefore, in this interval we can apply Van der Corput (since we can guarantee that in this interval the derivative $\Phi'_1(\alpha)$ is monotone) and obtain that the integral 
\[
\left|\int_I e^{i\frac 1 h \widetilde{\Phi}_1'(\alpha)}\Psi_7(\alpha,\tau)d\alpha\right|\lleq \qty(\norm{\Psi_7(\alpha,\tau)}_{L^\infty(I)}+\norm{\partial_\alpha \Psi_7(\alpha,\tau)}_{L^1(I)})\frac{h^{1/2}\alpha_c^{1/2}}{|y|^{1/2}}\approx \frac{h^{1/2}}{|y|^{1/2}}.
\]

Outside the interval, we can integrate by parts using that $|\partial_\alpha(\Psi_7/\widetilde\Phi'_1)|\lleq \alpha^{-3/2}/|y|$, because $|\widetilde\Phi'_1|\ggeq |y|$ and $|\widetilde\Phi''_1|\lleq |\widetilde\Phi'_1|/\alpha$. Then, since in the support of the amplitude $\alpha\ggeq h/|y|$, we obtain that $|I(\tau)|\lleq \sqrt{h/|y|}$.
\end{proof}

\textbf{AI Declaration.} All mathematical content was entirely developed by the author. AI tools were used only at a final stage to proofread the paper and check for potential mistakes. The author takes full responsibility for the content of the paper.

\bibliographystyle{alpha}
\bibliography{main}

\end{document}